\documentclass{article}
\usepackage{graphicx} % Required for inserting images
\usepackage{graphicx}%
\usepackage{multirow}%
\usepackage{amsmath,amssymb,amsfonts}%
\usepackage{amsthm}%
\usepackage{mathrsfs}%
\usepackage[title]{appendix}%
\usepackage{xcolor}%

\newtheorem{corollary}{Corollary}

\newtheorem{definition}{Definition}

\newtheorem{lemma}{Lemma}

\newtheorem{proposition}{Proposition}
\newtheorem{remark}{Remark}

\title{A Boltzmann equation for a thermally perfect gas}
\author{Niclas Bernhoff\\
Department of Mathematics and Computer Science,\\ Karlstad University, Sweden\\
 niclas.bernhoff@kau.se}

\begin{document}

\maketitle

\textbf{Abstract:}{\small \ For an ideal gas that is calorically perfect,
there is a well-established formulation of the Boltzmann collision operator
based on the introduction of a continuous (or discrete) variable to account
for the total internal energy. The specific heats and,\ correspondingly, the
number of internal degrees of freedom are assumed to not vary with the
temperature; to be temperature independent. In this work, we propose an
extension that may allow the specific heats and the number of internal
degrees to vary with the temperature, by introducing additional variables to
account for the internal energy. The main focus is on the case of additional
continuous variables, even if discrete variables are also considered. The
proposed collision operator is mathematically motivated, such that
fundamental relations between the specific internal energy, the specific
heats, the number of internal degrees of freedom, the speed of sound, and
the temperature are fulfilled.}



\section{Introduction\label{S1}}

The Boltzmann equation is a fundamental equation in mathematical physics.
Originally formulated for monatomic single species, extensions to more
complex gases are of great importance to better model many realistic
situations. Extensions to multi-component and polyatomic gases are such
important cases.

In this work, we focus on the case of polyatomic gases. The most common
approach is to introduce an extra independent variable to account for all
internal energies. This variable can be discrete \cite{WCU-64, ErnGio-94,
GS-99}, defined on a (infinitely) countable set, or continuous \cite{BDLP-94}%
, defined on (a subset of) the positive real line, see also Borsoni et al. 
\cite{BBG-21}\ for a unified approach. The general setting of Borsoni et al. 
\cite{BBG-21} also allows for more than one additional variable to account for
the internal energies, e.g., one continuous variable for the rotational part
and another discrete variable for the vibrational part of the internal
energy. The latter will also be considered in this work, even if our main
objective is to consider several continuous variables to model the internal
energy.

It is a standard approach \cite{BDLP-94, GP-23}, while considering a
continuous internal energy variable, to use a parametrization in the
collision operator (in one or another setting) inspired by Borgnakke-Larsen,
who introduced a procedure to simulate the collision process of a polyatomic
gas by Monte-Carlo methods \cite{BL-75}. Another approach is to start with
an unparametrized collision operator \cite{Be-23b, AB-26, Be-26a}, with the
possibility of obtaining the Borgnakke-Larsen form of the collision operator
by a corresponding parametrization.

To obtain the expected form of the specific internal energy, a weight
function $\varphi =\varphi \left( I\right) $ of the internal energy variable 
$I$ is introduced into the collision operator. For a calorically perfect
gas---for which the specific heats and, correspondingly, also the number of
internal degrees of freedom $\delta $ do not vary with the temperature---the
weight function can be chosen to be of power-law form $\varphi =I^{\delta
/2-1}$, where $\varphi =I^{\delta /2-1}$ represents the density of states.
This is the only density of states of power-law form that generate the
expected form of the specific internal energy, and it can additionally be
motivated for the rotational part of the internal energy if molecules 
are modeled as rigid rotors \cite{BBCG-26}. The theoretical motivation for
including vibrational energy in this setting is more unclear, and other
approaches might be needed. One such, already mentioned, is to introduce
additional (discrete) internal energy variables to account for the
vibrational part of the internal energy. A classical example of such an
approach is the introduction of a discrete variable to account for the
vibrational energy in the case where the molecules are modeled by a harmonic
oscillator; see Sec. \ref{SDIE} for a review. Then the specific heats and,
correspondingly, the number of (vibrational) internal degrees of freedom
will vary with the temperature.

Some desired fundamental relations between specific internal energy, 
specific heat, number of internal degrees of freedom, speed of
sound, and temperature are automatically fulfilled for a calorically
perfect gas with a density of states of the power-law form $\varphi
=I^{\delta /2-1}$, as well as for a calorically imperfect gas with
additional discrete variables introduced to account for the vibrational
energy if the molecules are viewed as harmonic oscillators.

The main objective of this work is to find a model with additional
continuous internal energy variable(s) such that the considered fundamental
relations are still satisfied. One possible approach could be, as in \cite%
{PS-22}, to extend the classical one-variable setting for calorically
perfect gases to calorically imperfect gases by assuming the number of
internal degrees of freedom $\delta $ in the density of states of power-law
form $\varphi =I^{\delta /2-1}$ to be a function of the temperature $\delta
=\delta \left( T\right) $. Then the desired form of the specific internal
energy will still be obtained, but some other desired relation involving the
specific heats will be violated.

Here we consider weight functions which have one factor of power-law form,
with a modified exponent, and an additional factor of exponential form. Then
the considered fundamental relations can be satisfied.

In this paper, we restrict the models to single species, but the models can
be extended to the case of multi-component gases with disparate masses and
different numbers of internal energies, including monatomic gases without
any internal energy, in a similar way as in \cite{Be-24a}. Then, chemical
reactions, in the form of dissociations and associations or recombinations,
and combinations of such, can also be introduced, following a line similar
to the one in \cite{Be-24c}. Moreover, resonant collisions \cite{BRS-24,
BBS-23} can be introduced in the line of \cite{AB-26, Be-26a}, assuming that
one or several of the internal energies are additionally conserved under a
collision; see Secs. \ref{SVRC}-\ref{SRVRC} where some specific examples are
considered.

We also want to mention that there are several contributions that model
thermally perfect gases by simplified models of, e.g., Bhatnagar-Gross-Krook
(BGK) type in the literature \cite{RS-16, KKA-19, BDM4-20, DMM-21, MMP-22,
AMR-24, BP-25}.

The paper is organized as follows. A general kinetic model with an arbitrary
(finite) number of internal energy variables is presented in Sec. \ref{SKM};
the collision operator in Sec. \ref{SCO}, collision invariants, equilibrium
distributions, that is, Maxwellian distributions or just Maxwellians, the
corresponding compressible Euler system in Sec. \ref{SCIMD}, the linearized
collision operator in Sec. \ref{SLCO}, and a related relation between the
speed of sound and the kernel of the linearized collision operator in Sec. %
\ref{SSSRR}. The case of a discrete internal energy variable, including the
particular case of a harmonic oscillator is reviewed in Sec. \ref{SDIE}.
Section \ref{SWFPLF} concerns the case of continuous internal energy
variables with weight functions of power-law times exponential form; in Sec. %
\ref{SFR} the implementation of the fundamental relations are considered, in
Sec. \ref{SNF} the collision operator is considered---in particular, for
variable hard sphere like cross sections---and in Sec. \ref{SBL}\ a
multi-internal energy formulation of Borgnakke-Larsen type is derived. An
explicit case, where the rotational part is modeled by the classical
(calorically perfect) setting with a density of states $\varphi =I^{\delta
/2-1}$, while the vibrational part accounts for calorically
imperfection---variation with the temperature---by a continuous model for a
harmonic oscillator, is exemplified in Sec. \ref{SEERV}: for standard
collisions---i.e., collisions where there is an exchange of energy between
the kinetic mode and both of the internal energy modes (rotational and
vibrational)---in Sec. \ref{SIC}---in the particular case of the fully
excited state in Sec. \ref{SFES}---and for resonant collisions in Secs. \ref%
{SVRC}-\ref{SRVRC}; in Sec. \ref{SVRC} the collisions are vibrationally
resonant---additional conservation of the vibrational part of the internal
energy under collisions---and in Sec. \ref{SRVRC} the collisions are both
rotationally and vibrationally resonant---additional conservation of both
the rotational and vibrational parts of the internal energy under
collisions. The proofs of some results are placed in the appendices.

\section{Kinetic model\label{SKM}}

In this section, the model considered is accounted for. We consider an ideal
gas, a single species of polyatomic molecules, with mass $m$, where the
polyatomicity is modeled by an internal energy vector $\mathbf{J}=\left(
J_{0},...,J_{N}\right) \in $ $\mathbb{R}_{+}^{N+1}$. The distribution
functions are nonnegative functions of the form $f=f\left( t,\mathbf{x},%
\boldsymbol{\xi },\mathbf{J}\right) $, with $t\in \mathbb{R}_{+}$, $\mathbf{x%
}=\left( x,y,z\right) \in \mathbb{R}^{3}$, and $\boldsymbol{\xi }=\left( \xi
_{x},\xi _{y},\xi _{z}\right) \in \mathbb{R}^{3}$. We assume, denoting by $%
k_{\mathrm{B}}$ the Boltzmann constant, the identity\ $c_{p}-c_{V}=k_{%
\mathrm{B}}/m$ for the specific heats at constant pressure $c_{p}$ and
volume $c_{V}$, respectively. Introducing the notation $\delta =\delta
(T)\in C^{1}\left( \mathbb{R}_{+}\right) $, with $\delta >0$, for the number
of internal degrees of freedom that might depend on the temperature $T$, the
specific internal energy is given by%
\begin{equation*}
e=\frac{3+\delta }{2}\frac{k_{\mathrm{B}}}{m}T\text{.}
\end{equation*}%
Then the specific heat at constant volume becomes%
\begin{equation*}
c_{V}=\frac{\mathrm{d}e}{\mathrm{d}T}=\frac{3+\left( T\delta \right)
^{\prime }}{2}\frac{k_{\mathrm{B}}}{m}\text{, where }\left( T\delta \right)
^{\prime }=\frac{\mathrm{d}\left( T\delta \right) }{\mathrm{d}T}\text{,}
\end{equation*}%
and consequently, the ratio of specific heats is given by 
\begin{equation}
\gamma =\frac{c_{p}}{c_{V}}=\frac{2+S}{S}=\frac{5+\left( T\delta \right)
^{\prime }}{3+\left( T\delta \right) ^{\prime }}\text{, with }S=\frac{2m}{k_{%
\mathrm{B}}}c_{V}=3+\left( T\delta \right) ^{\prime }\text{.}  \label{rsh}
\end{equation}%
For a calorically perfect gas, the number of internal degrees of freedom
does not vary with the temperature---$\delta $ is independent of $T$---and
the ratio of specific heats becomes $\gamma =\left( 5+\delta \right) /\left(
3+\delta \right) $, while for a calorically imperfect or thermally perfect
gas, the number of internal degrees of freedom does vary with the
temperature---$\delta $ depends on $T$---and the general formula $\left( \ref%
{rsh}\right) $ has to be applied.

We consider the real Hilbert space $\mathcal{\mathfrak{h:}}=L^{2}\left( 
\mathrm{d}\boldsymbol{\xi \,}\mathbf{\,}\mathrm{d}\mathbf{J}\right) $, with
inner product%
\begin{eqnarray}
\left( f,g\right) &=&\int_{\mathbb{R}^{3}\times \mathbb{R}_{+}^{N+1}}fg\,%
\mathrm{d}\boldsymbol{\xi \,}\mathrm{d}\mathbf{J}\text{ for }f,g\in
L^{2}\left( \mathrm{d}\boldsymbol{\xi \,}\mathbf{\,}\mathrm{d}\mathbf{J}%
\right) \text{, where}  \notag \\
\mathrm{d}\boldsymbol{\xi \,} &=&\mathrm{d}\xi _{x}\mathrm{d}\xi _{y}\mathrm{%
d}\xi _{z}\mathbf{\,}\text{and }\mathrm{d}\mathbf{J}=\mathrm{d}J_{0}...%
\mathrm{d}J_{N}\text{,}  \label{IP}
\end{eqnarray}%
and denote by%
\begin{equation*}
\left\Vert \mathbf{a}\right\Vert _{1}=\sum_{i=0}^{N}a_{i}\text{ for }\mathbf{%
a=(}a_{0},...,a_{N})\in \mathbb{R}_{+}^{n}\text{.}
\end{equation*}

The evolution of the distribution functions is (in the absence of external
forces) described by a Boltzmann equation%
\begin{equation}
\frac{\partial f}{\partial t}+\left( \boldsymbol{\xi }\cdot \nabla _{\mathbf{%
x}}\right) f=Q\left( f,f\right) \text{,}  \label{BE1}
\end{equation}%
where the collision operator $Q=Q\left( f,f\right) $ is a quadratic bilinear
operator that accounts for the change of velocities and internal energies of
particles due to binary collisions (assuming that the gas is rarefied, so
that higher order collisions are negligible).

A collision can be represented by two pre-collisional pairs, each pair
consisting of a microscopic velocity and an internal energy vector, $\left( 
\boldsymbol{\xi },\mathbf{J}\right) $ and $\left( \boldsymbol{\xi }_{\ast },%
\mathbf{J}_{\ast }\right) $, and two corresponding post-collisional pairs, $%
\left( \boldsymbol{\xi }^{\prime },\mathbf{J}^{\prime }\right) $ and $\left( 
\boldsymbol{\xi }_{\ast }^{\prime },\mathbf{J}_{\ast }^{\prime }\right) $.
The notation for pre- and post-collisional pairs may be interchanged as
well. Due to momentum and total energy conservation, the following relations
have to be satisfied by the pairs%
\begin{eqnarray*}
\boldsymbol{\xi }+\boldsymbol{\xi }_{\ast } &=&\boldsymbol{\xi }^{\prime }+%
\boldsymbol{\xi }_{\ast }^{\prime } \\
\frac{m}{2}\left\vert \boldsymbol{\xi }\right\vert ^{2}+\frac{m}{2}%
\left\vert \boldsymbol{\xi }_{\ast }\right\vert ^{2}+\left\Vert \mathbf{J}+%
\mathbf{J}_{\ast }\right\Vert _{1} &=&\frac{m}{2}\left\vert \boldsymbol{\xi }%
^{\prime }\right\vert ^{2}+\frac{m}{2}\left\vert \boldsymbol{\xi }_{\ast
}^{\prime }\right\vert ^{2}+\left\Vert \mathbf{J}^{\prime }+\mathbf{J}_{\ast
}^{\prime }\right\Vert _{1}\text{.}
\end{eqnarray*}%
The energy conservation can also be expressed through conservation of the
total energy in the center of mass frame%
\begin{equation*}
E:=\frac{m}{4}\left\vert \boldsymbol{\xi }-\boldsymbol{\xi }_{\ast
}\right\vert ^{2}+\left\Vert \mathbf{J}+\mathbf{J}_{\ast }\right\Vert _{1}=%
\frac{m}{4}\left\vert \boldsymbol{\xi }^{\prime }-\boldsymbol{\xi }_{\ast
}^{\prime }\right\vert ^{2}+\left\Vert \mathbf{J}^{\prime }+\mathbf{J}_{\ast
}^{\prime }\right\Vert _{1}=:E^{\prime }\text{,}
\end{equation*}%
and the center of mass velocity conservation through%
\begin{equation*}
\mathbf{G:}=\frac{\boldsymbol{\xi }+\boldsymbol{\xi }_{\ast }}{2}=\frac{%
\boldsymbol{\xi }^{\prime }+\boldsymbol{\xi }_{\ast }^{\prime }}{2}=:\mathbf{%
G}^{\prime }\text{.}
\end{equation*}%
The internal energy gap for the collision is given by%
\begin{equation*}
\Delta \mathbf{J}=\left\Vert \mathbf{J}^{\prime }+\mathbf{J}_{\ast }^{\prime
}-\mathbf{J}-\mathbf{J}_{\ast }\right\Vert _{1}=\sum_{i=0}^{N}\Delta
J_{i}=\sum_{i=0}^{N}\left( J_{i}^{\prime }+J_{i\ast }^{\prime
}-J_{i}-J_{i\ast }\right) \text{.}
\end{equation*}

\begin{remark}
\label{RRC}Resonant collisions, see \cite{BRS-24, BBS-23}, can be introduced
in the line of \cite{AB-26, Be-26a}. They can be completely elastic, such
that the total energy of all internal modes is conserved, i.e., $\Delta 
\mathbf{J}=\left\Vert \mathbf{J}^{\prime }+\mathbf{J}_{\ast }^{\prime }-%
\mathbf{J}-\mathbf{J}_{\ast }\right\Vert _{1}=0$, and, hence, the kinetic
energy, or the relative velocity, is also conserved,\ i.e., $\left\vert 
\mathbf{g}^{\prime }\right\vert =\left\vert \mathbf{g}\right\vert $, under a
collision. On the other hand, one can also consider cases where the energy
of some collection(s) of the internal modes is conserved, e.g., $\left\Vert 
\mathbf{J}_{i}^{\prime }+\mathbf{J}_{i\ast }^{\prime }-\mathbf{J}_{i}-%
\mathbf{J}_{i\ast }\right\Vert _{1}=0$, where $\mathbf{J}_{i}=\left(
0,...,0,J_{i},...,J_{N}\right) $, for some or several different $i\in
\left\{ 0,...,N\right\} $, under a collision. Note that $i=0$ corresponds to
the case of completely elastic collisions already mentioned. The model in
this paper can also be extended to the case of mixtures of gases with
disparate masses and different numbers of internal energies, including the
case of monatomic gases without any internal energy, in a similar way as in 
\cite{Be-24a}. Then, chemical reactions, in the form of dissociations and
associations, or recombinations, and combinations of such, can also be
introduced, following a line similar to the one in \cite{Be-24c}.
\end{remark}

\subsection{Collision operator\label{SCO}}

The collision operator in the Boltzmann equation $\left( \ref{BE1}\right) $
for polyatomic molecules can be defined via the bilinear form 
\begin{eqnarray}
Q(f,g) &=&\int_{\left( \mathbb{R}^{3}\times \mathbb{R}_{+}^{N+1}\right)
^{3}}W(\boldsymbol{\xi },\boldsymbol{\xi }_{\ast },\mathbf{J},\mathbf{J}%
_{\ast }\left\vert \boldsymbol{\xi }^{\prime },\boldsymbol{\xi }_{\ast
}^{\prime },\mathbf{J}^{\prime },\mathbf{J}_{\ast }^{\prime }\right. ) 
\notag \\
&&\times \left( \frac{f^{\prime }g_{\ast }^{\prime }+f_{\ast }^{\prime
}g^{\prime }}{\varphi ^{\prime }\varphi _{\ast }^{\prime }}-\frac{fg_{\ast
}+f_{\ast }g}{\varphi \varphi _{\ast }}\right) \,\mathrm{d}\boldsymbol{\xi }%
_{\ast }\mathrm{d}\boldsymbol{\xi }^{\prime }\mathrm{d}\boldsymbol{\xi }%
_{\ast }^{\prime }\mathrm{d}\mathbf{J}_{\ast }\mathrm{d}\mathbf{J}^{\prime }%
\mathrm{d}\mathbf{J}_{\ast }^{\prime }\text{,}  \label{CO}
\end{eqnarray}%
where $\varphi =\varphi \left( \mathbf{J}\right) =\prod_{i=0}^{N}\varphi
_{i}\left( J_{i}\right) $ for weight functions $\varphi _{i}=\varphi
_{i}\left( J_{i}\right) $ ($\left. \varphi _{i}\right\vert _{J_{i}>0}>0$)
for $i\in \left\{ 0,...,N\right\} $. Here and below, the abbreviations%
\begin{equation}
h_{\ast }=h\left( \boldsymbol{\xi }_{\ast },\mathbf{J}_{\ast }\right) \text{%
, }h^{\prime }=h\left( \boldsymbol{\xi }^{\prime },\mathbf{J}^{\prime
}\right) \text{, and }h_{\ast }^{\prime }=h\left( \boldsymbol{\xi }_{\ast
}^{\prime },\mathbf{J}_{\ast }^{\prime }\right)  \label{abbrev}
\end{equation}%
are used, where $h=h\left( \boldsymbol{\xi },\mathbf{J}\right) $ might
depend on more (or fewer) variables omitted here. The weight function $%
\varphi _{i}=\varphi _{i}\left( J_{i}\right) $ is also a function (possibly
constant) of a pre-defined function $T_{i}=T_{i}\left( t,\mathbf{x}\right) $
of time $t\in \mathbb{R}_{+}$ and position $\mathbf{x}\in \mathbb{R}^{3}$
for $i\in \left\{ 0,...,N\right\} $. Moreover, the weight functions are
supposed to be normalized such that 
\begin{equation*}
\dfrac{1}{k_{\mathrm{B}}T_{i}}\int\limits_{0}^{\infty }\varphi _{i}\left(
J_{i}\right) e^{-J_{i}/\left( k_{\mathrm{B}}T_{i}\right) }\mathrm{d}J_{i}=1%
\text{.}
\end{equation*}%
Then we define the number of internal degrees of freedom by 
\begin{equation}
\delta =\sum\limits_{i=0}^{N}\delta _{i}\text{, where }\delta _{i}=\dfrac{2}{%
\left( k_{\mathrm{B}}T_{i}\right) ^{2}}\int\limits_{0}^{\infty }J_{i}\varphi
_{i}\left( J_{i}\right) e^{-J_{i}/\left( k_{\mathrm{B}}T_{i}\right) }\mathrm{%
d}J_{i}\text{ for }i\in \left\{ 0,...,N\right\} \text{,}  \label{NIDF}
\end{equation}%
and the temperature $T=T\left( t,\mathbf{x}\right) $ by%
\begin{equation}
T=\dfrac{2}{\left( 3+\delta \right) nk_{\mathrm{B}}}\left( f,\dfrac{m}{2}%
\left\vert \boldsymbol{\xi }-\mathbf{u}\right\vert ^{2}+\left\Vert \mathbf{J}%
\right\Vert _{1}\right) \text{, where }n=\left( f,1\right) \text{ and }%
\mathbf{u}=\frac{1}{n}\left( f,\boldsymbol{\xi }\right) \text{.}  \label{TD}
\end{equation}%
One possibility, and the case that we mainly will consider in this paper, is
to choose $T_{0}=...=T_{N}=T$, but then the temperature $T$ has to be
pre-defined in some way, see \cite{KKA-19}. This is of particular importance
in applications, but will not have any explicit influence on the\ general
results here. Another approach is to assume, as we do in the specific case
considered in Section $\ref{SEERV}$, a given expression for the number of
internal degrees of freedom and then $T$ is (implicitly) defined by either
of the expressions $\left( \ref{NIDF}\right) $-$\left( \ref{TD}\right) $.
The weight functions might be temperature dependent---like in \cite{PS-22}
for a scalar (with $N=0$) power-law weight function---and through their
dependence on $T=T\left( t,\mathbf{x}\right) $ dependent on time $t\in 
\mathbb{R}_{+}$ and position $\mathbf{x}\in \mathbb{R}^{3}$. However, note
that the collision operator $\left( \ref{CO}\right) $ acts only on $\left( 
\boldsymbol{\xi },\mathbf{J}\right) $ and that $\left( t,\mathbf{x}\right) $
are seen as parameters in the collision operator.

The transition probabilities $W(\boldsymbol{\xi },\boldsymbol{\xi }_{\ast },%
\mathbf{J},\mathbf{J}_{\ast }\left\vert \boldsymbol{\xi }^{\prime },%
\boldsymbol{\xi }_{\ast }^{\prime },\mathbf{J}^{\prime },\mathbf{J}_{\ast
}^{\prime }\right. )$ are of the form%
\begin{eqnarray}
&&W(\boldsymbol{\xi },\boldsymbol{\xi }_{\ast },\mathbf{J},\mathbf{J}_{\ast
}\left\vert \boldsymbol{\xi }^{\prime },\boldsymbol{\xi }_{\ast }^{\prime },%
\mathbf{J}^{\prime },\mathbf{J}_{\ast }^{\prime }\right. )  \notag \\
&=&\varphi \varphi _{\ast }\sigma \frac{\left\vert \mathbf{g}\right\vert }{%
\left\vert \mathbf{g}^{\prime }\right\vert }\boldsymbol{\delta }_{3}(%
\boldsymbol{\xi }+\boldsymbol{\xi }_{\ast }-\boldsymbol{\xi }^{\prime }-%
\boldsymbol{\xi }_{\ast }^{\prime })  \notag \\
&&\times \boldsymbol{\delta }_{1}(\frac{m}{2}\left( \left\vert \boldsymbol{%
\xi }\right\vert ^{2}+\left\vert \boldsymbol{\xi }_{\ast }\right\vert
^{2}-\left\vert \boldsymbol{\xi }^{\prime }\right\vert ^{2}-\left\vert 
\boldsymbol{\xi }_{\ast }^{\prime }\right\vert ^{2}\right) -\Delta \mathbf{J)%
}  \notag \\
&=&\frac{\varphi \varphi _{\ast }}{8}\sigma \frac{\left\vert \mathbf{g}%
\right\vert }{\left\vert \mathbf{g}^{\prime }\right\vert }\boldsymbol{\delta 
}_{3}(\mathbf{G}-\mathbf{G}^{\prime })\boldsymbol{\delta }_{1}(E-E^{\prime })
\notag \\
&=&\frac{\varphi \varphi _{\ast }}{4m}\sigma \frac{\left\vert \mathbf{g}%
\right\vert }{\left\vert \mathbf{g}^{\prime }\right\vert ^{2}}\boldsymbol{%
\delta }_{3}(\mathbf{G}-\mathbf{G}^{\prime })\boldsymbol{\delta }_{1}(\sqrt{%
\left\vert \mathbf{g}\right\vert ^{2}-\frac{4}{m}\Delta \mathbf{J}}%
-\left\vert \mathbf{g}^{\prime }\right\vert )\mathbf{1}_{m\left\vert \mathbf{%
g}\right\vert ^{2}>4\Delta \mathbf{J}}\text{, }  \notag \\
&&\text{where }\sigma =\sigma \left( \left\vert \mathbf{g}\right\vert
,\left\vert \cos \theta \right\vert ,\mathbf{J},\mathbf{J}_{\ast },\mathbf{J}%
^{\prime },\mathbf{J}_{\ast }^{\prime }\right) >0\text{ \ a.e., with }\cos
\theta =\frac{\mathbf{g}\cdot \mathbf{g}^{\prime }}{\left\vert \mathbf{g}%
\right\vert \left\vert \mathbf{g}^{\prime }\right\vert }\text{,}  \notag \\
&&\text{ }\mathbf{g}=\boldsymbol{\xi }-\boldsymbol{\xi }_{\ast }\text{, }%
\mathbf{g}^{\prime }=\boldsymbol{\xi }^{\prime }-\boldsymbol{\xi }_{\ast
}^{\prime }\text{, and }\Delta \mathbf{J}=\left\Vert \mathbf{J}^{\prime }+%
\mathbf{J}_{\ast }^{\prime }-\mathbf{J}-\mathbf{J}_{\ast }\right\Vert _{1}%
\text{.}  \label{tp}
\end{eqnarray}%
Here $\boldsymbol{\delta }_{3}$ and $\boldsymbol{\delta }_{1}$ denote
Dirac's delta function in $\mathbb{R}^{3}$ and $\mathbb{R}$, respectively;
taking into account the conservation of momentum and total energy.
Furthermore, it is assumed that the scattering cross sections $\sigma $
satisfy the microreversibility condition%
\begin{equation}
\varphi \varphi _{\ast }\left\vert \mathbf{g}\right\vert ^{2}\sigma \left(
\left\vert \mathbf{g}\right\vert ,\left\vert \cos \theta \right\vert ,%
\mathbf{J},\mathbf{J}_{\ast },\mathbf{J}^{\prime },\mathbf{J}_{\ast
}^{\prime }\right) =\varphi ^{\prime }\varphi _{\ast }^{\prime }\left\vert 
\mathbf{g}^{\prime }\right\vert ^{2}\sigma \left( \left\vert \mathbf{g}%
^{\prime }\right\vert ,\left\vert \cos \theta \right\vert ,\mathbf{J}%
^{\prime },\mathbf{J}_{\ast }^{\prime },\mathbf{J},\mathbf{J}_{\ast }\right) 
\text{.}  \label{mr}
\end{equation}%
Moreover, assuming that the cross section is invariant if interchanging
particles in a collision, the scattering cross sections $\sigma $ are
assumed to satisfy the symmetry relations%
\begin{eqnarray}
\sigma \left( \left\vert \mathbf{g}\right\vert ,\left\vert \cos \theta
\right\vert ,\mathbf{J},\mathbf{J}_{\ast },\mathbf{J}^{\prime },\mathbf{J}%
_{\ast }^{\prime }\right) &=&\sigma \left( \left\vert \mathbf{g}\right\vert
,\left\vert \cos \theta \right\vert ,\mathbf{J}_{\ast },\mathbf{J},\mathbf{J}%
^{\prime },\mathbf{J}_{\ast }^{\prime }\right)  \notag \\
&=&\sigma \left( \left\vert \mathbf{g}\right\vert ,\left\vert \cos \theta
\right\vert ,\mathbf{J}_{\ast },\mathbf{J},\mathbf{J}_{\ast }^{\prime },%
\mathbf{J}^{\prime }\right) \text{.}  \label{sr}
\end{eqnarray}%
The invariance under change of particles in a collision, which follows by
the definition of the transition probability $\left( \ref{tp}\right) $ and
the symmetry relations $\left( \ref{sr}\right) $ for the collision
frequency, and the microreversibility of the collisions $\left( \ref{mr}%
\right) $, imply that the transition probabilities $\left( \ref{tp}\right) $
satisfy the relations%
\begin{eqnarray}
W(\boldsymbol{\xi },\boldsymbol{\xi }_{\ast },\mathbf{J},\mathbf{J}_{\ast
}\left\vert \boldsymbol{\xi }^{\prime },\boldsymbol{\xi }_{\ast }^{\prime },%
\mathbf{J}^{\prime },\mathbf{J}_{\ast }^{\prime }\right. ) &=&W(\boldsymbol{%
\xi }_{\ast },\boldsymbol{\xi },\mathbf{J}_{\ast },\mathbf{J}\left\vert 
\boldsymbol{\xi }_{\ast }^{\prime },\boldsymbol{\xi }^{\prime },\mathbf{J}%
_{\ast }^{\prime },\mathbf{J}^{\prime }\right. )  \notag \\
W(\boldsymbol{\xi },\boldsymbol{\xi }_{\ast },\mathbf{J},\mathbf{J}_{\ast
}\left\vert \boldsymbol{\xi }^{\prime },\boldsymbol{\xi }_{\ast }^{\prime },%
\mathbf{J}^{\prime },\mathbf{J}_{\ast }^{\prime }\right. ) &=&W(\boldsymbol{%
\xi }^{\prime },\boldsymbol{\xi }_{\ast }^{\prime },\mathbf{J}^{\prime },%
\mathbf{J}_{\ast }^{\prime }\left\vert \boldsymbol{\xi },\boldsymbol{\xi }%
_{\ast },\mathbf{J},\mathbf{J}_{\ast }\right. )  \notag \\
W(\boldsymbol{\xi },\boldsymbol{\xi }_{\ast },\mathbf{J},\mathbf{J}_{\ast
}\left\vert \boldsymbol{\xi }^{\prime },\boldsymbol{\xi }_{\ast }^{\prime },%
\mathbf{J}^{\prime },\mathbf{J}_{\ast }^{\prime }\right. ) &=&W(\boldsymbol{%
\xi },\boldsymbol{\xi }_{\ast },\mathbf{J},\mathbf{J}_{\ast }\left\vert 
\boldsymbol{\xi }_{\ast }^{\prime },\boldsymbol{\xi }^{\prime },\mathbf{J}%
_{\ast }^{\prime },\mathbf{J}^{\prime }\right. )\text{.}  \label{rel1}
\end{eqnarray}

\subsection{Collision invariants and Maxwellian distributions\label{SCIMD}}

The following lemma follows directly from the relations $\left( \ref{rel1}%
\right) $.

\begin{lemma}
\label{LIM}The measure 
\begin{equation*}
\mathrm{d}\mathbf{A}=W(\boldsymbol{\xi },\boldsymbol{\xi }_{\ast },\mathbf{J}%
,\mathbf{J}_{\ast }\left\vert \boldsymbol{\xi }^{\prime },\boldsymbol{\xi }%
_{\ast }^{\prime },\mathbf{J}^{\prime },\mathbf{J}_{\ast }^{\prime }\right.
)\,\mathrm{d}\boldsymbol{\xi }\,\mathrm{d}\boldsymbol{\xi }_{\ast }\mathrm{d}%
\boldsymbol{\xi }^{\prime }\mathrm{d}\boldsymbol{\xi }_{\ast }^{\prime }%
\mathrm{d}\mathbf{J}\,\mathrm{d}\mathbf{J}_{\ast }\mathrm{d}\mathbf{J}%
^{\prime }\mathrm{d}\mathbf{J}_{\ast }^{\prime }
\end{equation*}%
is invariant under the respective interchanges of variables%
\begin{eqnarray}
\left( \boldsymbol{\xi },\boldsymbol{\xi }_{\ast },\mathbf{J},\mathbf{J}%
_{\ast }\right) &\leftrightarrow &\left( \boldsymbol{\xi }^{\prime },%
\boldsymbol{\xi }_{\ast }^{\prime },\mathbf{J}^{\prime },\mathbf{J}_{\ast
}^{\prime }\right) \text{,}  \notag \\
\left( \boldsymbol{\xi },\mathbf{J}\right) &\leftrightarrow &\left( 
\boldsymbol{\xi }_{\ast },\mathbf{J}_{\ast }\right) \text{, and}  \notag \\
\left( \boldsymbol{\xi }^{\prime },\mathbf{J}^{\prime }\right)
&\leftrightarrow &\left( \boldsymbol{\xi }_{\ast }^{\prime },\mathbf{J}%
_{\ast }^{\prime }\right) \text{.}  \label{tr1}
\end{eqnarray}
\end{lemma}

The weak form of the collision operator $Q(f,f)$ reads%
\begin{equation*}
\left( Q(f,f),g\right) =\int_{\left( \mathbb{R}^{3}\times \mathbb{R}%
_{+}^{N+1}\right) ^{4}}\left( \frac{f^{\prime }f_{\ast }^{\prime }}{\varphi
^{\prime }\varphi _{\ast }^{\prime }}-\frac{ff_{\ast }}{\varphi \varphi
_{\ast }}\right) g\,\mathrm{d}\mathbf{A}
\end{equation*}%
for functions $g=g\left( \boldsymbol{\xi },\mathbf{J}\right) $ such that the
integral is defined.

The following proposition is obtained by applying Lemma $\ref{LIM}$.

\begin{proposition}
\label{PWF}Let $g=g\left( \boldsymbol{\xi },\mathbf{J}\right) $ be such that%
\begin{equation*}
\int_{\left( \mathbb{R}^{3}\times \mathbb{R}_{+}^{N+1}\right) ^{4}}\left( 
\frac{f^{\prime }f_{\ast }^{\prime }}{\varphi ^{\prime }\varphi _{\ast
}^{\prime }}-\frac{ff_{\ast }}{\varphi \varphi _{\ast }}\right) g\,\mathrm{d}%
\mathbf{A}
\end{equation*}%
is defined. Then%
\begin{equation*}
\left( Q(f,f),g\right) =\frac{1}{4}\int_{\left( \mathbb{R}^{3}\times \mathbb{%
R}_{+}^{N+1}\right) ^{4}}\left( \frac{f^{\prime }f_{\ast }^{\prime }}{%
\varphi ^{\prime }\varphi _{\ast }^{\prime }}-\frac{ff_{\ast }}{\varphi
\varphi _{\ast }}\right) \left( g+g_{\ast }-g^{\prime }-g_{\ast }^{\prime
}\right) \,\mathrm{d}\mathbf{A}.
\end{equation*}
\end{proposition}

Consequently, we introduce the concept of collision invariant.

\begin{definition}
A function $g=g\left( \boldsymbol{\xi },\mathbf{J}\right) \ $is defined as a
collision invariant if%
\begin{equation}
\left( g+g_{\ast }-g^{\prime }-g_{\ast }^{\prime }\right) W(\boldsymbol{\xi }%
,\boldsymbol{\xi }_{\ast },\mathbf{J},\mathbf{J}_{\ast }\left\vert 
\boldsymbol{\xi }^{\prime },\boldsymbol{\xi }_{\ast }^{\prime },\mathbf{J}%
^{\prime },\mathbf{J}_{\ast }^{\prime }\right. )=0\text{ a.e. .}  \label{CI}
\end{equation}
\end{definition}

It is clear that $1,$ $\xi _{x},$ $\xi _{y},$ $\xi _{z},$ and $m\left\vert 
\boldsymbol{\xi }\right\vert ^{2}+2\left\Vert \mathbf{J}\right\Vert _{1}$
are collision invariants; in correspondence to the conservation of mass,
momentum, and total energy. In fact, we have the following proposition; cf. 
\cite{Be-23b}.

\begin{proposition}
\label{PCO}The vector space of collision invariants is generated by 
\begin{equation*}
\left\{ 1,\xi _{x},\xi _{y},\xi _{z},m\left\vert \boldsymbol{\xi }%
\right\vert ^{2}+2\left\Vert \mathbf{J}\right\Vert _{1}\right\} \text{.}
\end{equation*}
\end{proposition}

Define%
\begin{equation*}
\mathcal{W}\left[ f\right] :=\left( Q(f,f),\log \left( \varphi
\,^{-1}f\right) \right) .
\end{equation*}%
It follows by Proposition $\ref{PWF}$ that%
\begin{equation*}
\mathcal{W}\left[ f\right] =-\frac{1}{4}\int\limits_{\left( \mathbb{R}%
^{3}\times \mathbb{R}_{+}^{N+1}\right) ^{4}}\!\frac{ff_{\ast }}{\varphi
\varphi _{\ast }}\left( \frac{\varphi \varphi _{\ast }f^{\prime }f_{\ast
}^{\prime }}{ff_{\ast }\varphi ^{\prime }\varphi _{\ast }^{\prime }}%
-1\right) \log \!\left( \frac{\varphi \varphi _{\ast }f^{\prime }f_{\ast
}^{\prime }}{ff_{\ast }\varphi ^{\prime }\varphi _{\ast }^{\prime }}\right)
\,\mathrm{d}\mathbf{A}\text{.}
\end{equation*}%
Since $\left( x-1\right) \mathrm{log}\left( x\right) \geq 0$ for $x>0$, with
equality if and only if $x=1$,%
\begin{equation*}
\mathcal{W}\left[ f\right] \leq 0\text{,}
\end{equation*}%
with equality if and only if 
\begin{equation}
\left( \frac{ff_{\ast }}{\varphi \varphi _{\ast }}-\frac{f^{\prime }f_{\ast
}^{\prime }}{\varphi ^{\prime }\varphi _{\ast }^{\prime }}\right) W(%
\boldsymbol{\xi },\boldsymbol{\xi }_{\ast },\mathbf{J},\mathbf{J}_{\ast
}\left\vert \boldsymbol{\xi }^{\prime },\boldsymbol{\xi }_{\ast }^{\prime },%
\mathbf{J}^{\prime },\mathbf{J}_{\ast }^{\prime }\right. )=0\text{ a.e.,}
\label{MP}
\end{equation}%
or, equivalently, if and only if $Q(f,f)\equiv 0$.

For any equilibrium, or Maxwellian, distribution $M$, $Q(M,M)\equiv 0$, and
therefore it follows, by relation $\left( \ref{MP}\right) $, that 
\begin{equation*}
\left( \log \frac{M}{\varphi }+\log \frac{M_{\ast }}{\varphi _{\ast }}-\log 
\frac{M^{\prime }}{\varphi ^{\prime }}-\log \frac{M_{\ast }^{\prime }}{%
\varphi _{\ast }^{\prime }}\right) W(\boldsymbol{\xi },\boldsymbol{\xi }%
_{\ast },\mathbf{J},\mathbf{J}_{\ast }\left\vert \boldsymbol{\xi }^{\prime },%
\boldsymbol{\xi }_{\ast }^{\prime },\mathbf{J}^{\prime },\mathbf{J}_{\ast
}^{\prime }\right. )=0\text{ a.e. .}
\end{equation*}%
Hence, $\log \dfrac{M}{\varphi }$ is a collision invariant, and the
Maxwellian distributions are of the form 
\begin{eqnarray*}
M &=&\dfrac{n_{\dag }m^{3/2}\varphi }{\left( 2\pi \right) ^{3/2}\left( k_{%
\mathrm{B}}T_{\dag }\right) ^{\left( 5+2N\right) /2}}e^{-m\left\vert 
\boldsymbol{\xi }-\mathbf{u}\right\vert ^{2}/\left( 2k_{\mathrm{B}}T_{\dag
}\right) -\left\Vert \mathbf{J}\right\Vert _{1}/\left( k_{\mathrm{B}}T_{\dag
}\right) }=M_{\mathrm{tr}}\prod_{i=0}^{N}M_{i}\text{,} \\
M_{\mathrm{tr}} &=&\dfrac{n_{\dag }m^{3/2}}{\left( 2\pi k_{\mathrm{B}%
}T_{\dag }\right) ^{3/2}}e^{-m\left\vert \boldsymbol{\xi }-\mathbf{u}%
\right\vert ^{2}/\left( 2k_{\mathrm{B}}T_{\dag }\right) }\text{, }M_{i}=%
\dfrac{\varphi _{i}}{k_{\mathrm{B}}T_{\dag }}e^{-J_{i}/\left( k_{\mathrm{B}%
}T_{\dag }\right) }\text{, }i\in \left\{ 0,...,N\right\} \text{.}
\end{eqnarray*}%
Here 
\begin{equation*}
n_{\dag }=(\dfrac{M}{\varphi },1)\text{, }\mathbf{u}=\dfrac{1}{n_{\dag }}(%
\dfrac{M}{\varphi },\boldsymbol{\xi )}\text{, }T_{\dag }=\dfrac{2}{\left(
5+2N\right) n_{\dag }k_{\mathrm{B}}}(\dfrac{M}{\varphi },m\frac{\left\vert 
\boldsymbol{\xi }-\mathbf{u}\right\vert ^{2}}{2}+\left\Vert \mathbf{J}%
\right\Vert _{1})\text{.}
\end{equation*}%
Note that, for $i\in \left\{ 0,...,N\right\} $ if $T_{i}=T_{\ast }$ then%
\begin{equation*}
\int\limits_{0}^{\infty }\dfrac{M_{i}}{\varphi _{i}}\mathrm{d}%
J_{i}=\int\limits_{0}^{\infty }M_{i}\mathrm{d}J_{i}=1\text{ and }\frac{%
\delta _{i}}{2}\int\limits_{0}^{\infty }J_{i}\dfrac{M_{i}}{\varphi _{i}}%
\mathrm{d}J_{i}=\int\limits_{0}^{\infty }J_{i}M_{i}\mathrm{d}J_{i}=k_{%
\mathrm{B}}T_{\dag }\text{,}
\end{equation*}%
and, hence, if $T_{0}=...=T_{N}=T_{\ast }$ then%
\begin{eqnarray*}
n_{\dag } &=&(\dfrac{M}{\varphi },1)=\left( M,1\right) =n\text{, }\mathbf{u}=%
\dfrac{1}{n_{\dag }}(\dfrac{M}{\varphi },\boldsymbol{\xi )}=\dfrac{1}{n}%
\left( M,\boldsymbol{\xi }\right) \text{, and } \\
T_{\dag } &=&\dfrac{2}{\left( 5+2N\right) n_{\dag }k_{\mathrm{B}}}(\dfrac{M}{%
\varphi },\dfrac{m}{2}\left\vert \boldsymbol{\xi }-\mathbf{u}\right\vert
^{2}+\left\Vert \mathbf{J}\right\Vert _{1}) \\
&=&\dfrac{2}{\left( 5+\delta \right) nk_{\mathrm{B}}}(M,\dfrac{m}{2}%
\left\vert \boldsymbol{\xi }-\mathbf{u}\right\vert ^{2}+\left\Vert \mathbf{J}%
\right\Vert _{1})=T\text{,}
\end{eqnarray*}%
where 
\begin{equation}
\delta =\sum\limits_{i=0}^{N}\delta _{i}\text{, with }\delta _{i}=\dfrac{2}{%
k_{\mathrm{B}}T}\int\limits_{0}^{\infty }J_{i}M_{i}\mathrm{d}J_{i}\text{ for 
}i\in \left\{ 0,...,N\right\} \text{.}  \label{NIDF2}
\end{equation}%
In addition, any Maxwellian distribution $M$ satisfies relation $\left( \ref%
{MP}\right) $.

From now on we assume that $T_{0}=...=T_{N}=T_{\dag }=T$.

By a standard procedure, the following compressible Euler system 
\begin{eqnarray}
\frac{\partial \rho }{\partial t}+\nabla _{\mathbf{x}}\cdot \left( \rho 
\mathbf{u}\right) &=&0\text{,}  \notag \\
\frac{\partial }{\partial t}\left( \rho \mathbf{u}\right) +\nabla _{\mathbf{x%
}}\cdot \left( \rho \mathbf{u\otimes u}\right) +\frac{k_{B}}{m}\nabla _{%
\mathbf{x}}\left( \rho T\right) &=&0\text{,}  \notag \\
\frac{\partial }{\partial t}\left( \rho \left( \frac{1}{2}\left\vert \mathbf{%
u}\right\vert ^{2}+\frac{3+\delta }{2}\frac{k_{B}}{m}T\right) \right)
+\nabla _{\mathbf{x}}\cdot \left( \rho \mathbf{u}\left( \frac{1}{2}%
\left\vert \mathbf{u}\right\vert ^{2}+\frac{5+\delta }{2}\frac{k_{B}}{m}%
T\right) \right) &=&0\text{,}  \notag
\end{eqnarray}%
with $\rho =mn$, or the equivalent compressible Euler system%
\begin{eqnarray}
\frac{\partial \rho }{\partial t}+\nabla _{\mathbf{x}}\cdot \left( \rho 
\mathbf{u}\right) &=&0\text{,}  \notag \\
\rho \frac{\partial }{\partial t}\mathbf{u}+\rho \left( \mathbf{u}\cdot
\nabla _{\mathbf{x}}\right) \mathbf{u}+\frac{k_{B}}{m}\nabla _{\mathbf{x}%
}\left( \rho T\right) &=&0\text{,}  \notag \\
\frac{\partial T}{\partial t}+\mathbf{u}\cdot \nabla _{\mathbf{x}}T+\left(
\gamma -1\right) T\,\nabla _{\mathbf{x}}\cdot \mathbf{u} &=&0\text{,}  \notag
\end{eqnarray}%
can be obtained.

\begin{remark}
The characteristics of the compressible one-dimensional system are 
\begin{equation*}
\left\{ u-c,u,u+c\right\} \text{, }
\end{equation*}%
where $c=\sqrt{\gamma p/\rho }=\sqrt{\gamma k_{\mathrm{B}}T/m}$ is the speed
of sound.
\end{remark}

\subsection{Linearized collision operator\label{SLCO}}

Consider deviations of a Maxwellian distribution 
\begin{equation*}
M=\dfrac{nm^{3/2}\varphi }{\left( 2\pi \right) ^{3/2}\left( k_{\mathrm{B}%
}T\right) ^{\left( 5+2N\right) /2}}e^{-m\left\vert \boldsymbol{\xi }-\mathbf{%
u}\right\vert ^{2}/\left( 2k_{\mathrm{B}}T\right) -\left\Vert \mathbf{J}%
\right\Vert _{1}/\left( k_{\mathrm{B}}T\right) }
\end{equation*}%
of the form%
\begin{equation}
f=M+M^{1/2}h\text{.}  \label{lin}
\end{equation}%
Then the linearized collision operator $\mathcal{L}$ is given by \ 
\begin{equation}
\mathcal{L}h=-2M^{-1/2}Q(M,M^{1/2}h)=\nu h-K\left( h\right) \text{,}
\label{dec}
\end{equation}%
where%
\begin{eqnarray}
\nu &=&\int_{\left( \mathbb{R}^{3}\times \mathbb{R}_{+}^{N+1}\right) ^{3}}\!%
\frac{M_{\ast }}{\varphi \varphi _{\ast }}W(\boldsymbol{\xi },\boldsymbol{%
\xi }_{\ast },\mathbf{J},\mathbf{J}_{\ast }\left\vert \boldsymbol{\xi }%
^{\prime },\boldsymbol{\xi }_{\ast }^{\prime },\mathbf{J}^{\prime },\mathbf{J%
}_{\ast }^{\prime }\right. )\mathrm{d}\boldsymbol{\xi }_{\ast }\mathrm{d}%
\boldsymbol{\xi }^{\prime }\mathrm{d}\boldsymbol{\xi }_{\ast }^{\prime }%
\mathrm{d}\mathbf{J}_{\ast }\mathrm{d}\mathbf{J}^{\prime }\mathrm{d}\mathbf{J%
}_{\ast }^{\prime }\text{,}  \notag \\
K\left( h\right) &=&\int_{\left( \mathbb{R}^{3}\times \mathbb{R}%
_{+}^{N+1}\right) ^{3}}\frac{\left( MM_{\ast }M^{\prime }M_{\ast }^{\prime
}\right) ^{1/2}}{M^{1/2}\left( \varphi \varphi _{\ast }\varphi ^{\prime
}\varphi _{\ast }^{\prime }\right) ^{1/2}}\left( \frac{h^{\prime }}{\left(
M^{\prime }\right) ^{1/2}}+\frac{h_{\ast }^{\prime }}{\left( M_{\ast
}^{\prime }\right) ^{1/2}}-\frac{h_{\ast }}{M_{\ast }^{1/2}}\right) \, 
\notag \\
&&\times W(\boldsymbol{\xi },\boldsymbol{\xi }_{\ast },\mathbf{J},\mathbf{J}%
_{\ast }\left\vert \boldsymbol{\xi }^{\prime },\boldsymbol{\xi }_{\ast
}^{\prime },\mathbf{J}^{\prime },\mathbf{J}_{\ast }^{\prime }\right. )%
\mathrm{d}\boldsymbol{\xi }_{\ast }\mathrm{d}\boldsymbol{\xi }^{\prime }%
\mathrm{d}\boldsymbol{\xi }_{\ast }^{\prime }\mathrm{d}\mathbf{J}_{\ast }%
\mathrm{d}\mathbf{J}^{\prime }\mathrm{d}\mathbf{J}_{\ast }^{\prime }\text{.}
\label{dec1}
\end{eqnarray}%
The following lemma follows immediately from Lemma $\ref{LIM}$.

\begin{lemma}
\label{LIMLO}The measure 
\begin{equation*}
\mathrm{d}\widetilde{\mathbf{A}}=\frac{\left( MM_{\ast }M^{\prime }M_{\ast
}^{\prime }\right) ^{1/2}}{\left( \varphi \varphi _{\ast }\varphi ^{\prime
}\varphi _{\ast }^{\prime }\right) ^{1/2}}\mathrm{d}\mathbf{A}
\end{equation*}%
is invariant under each of the respective interchanges of variables $\left( %
\ref{tr1}\right) $.
\end{lemma}

The weak form of the linearized collision operator $\mathcal{L}$ reads%
\begin{equation*}
\left( \mathcal{L}h,g\right) =\int_{\left( \mathbb{R}^{3}\times \mathbb{R}%
_{+}^{N+1}\right) ^{4}}\left( \frac{h}{M^{1/2}}+\frac{h_{\ast }}{M_{\ast
}^{1/2}}-\frac{h^{\prime }}{\left( M^{\prime }\right) ^{1/2}}-\frac{h_{\ast
}^{\prime }}{\left( M_{\ast }^{\prime }\right) ^{1/2}}\right) \frac{g}{%
M^{1/2}}\,\mathrm{d}\widetilde{\mathbf{A}}
\end{equation*}%
for such $g=g\left( \boldsymbol{\xi },\mathbf{J}\right) $ that the integral
is defined. Applying Lemma $\ref{LIMLO}$, we obtain the following lemma.

\begin{lemma}
\label{LWLO}Let $g=g\left( \boldsymbol{\xi },\mathbf{J}\right) $ be such that%
\begin{equation*}
\int_{\left( \mathbb{R}^{3}\times \mathbb{R}_{+}^{N+1}\right) ^{4}}\left( 
\frac{h}{M^{1/2}}+\frac{h_{\ast }}{M_{\ast }^{1/2}}-\frac{h^{\prime }}{%
\left( M^{\prime }\right) ^{1/2}}-\frac{h_{\ast }^{\prime }}{\left( M_{\ast
}^{\prime }\right) ^{1/2}}\right) \frac{g}{M^{1/2}}\,\mathrm{d}\widetilde{%
\mathbf{A}}
\end{equation*}%
is defined. Then%
\begin{eqnarray*}
\left( \mathcal{L}h,g\right) &=&\frac{1}{4}\int_{\left( \mathbb{R}^{3}\times 
\mathbb{R}_{+}^{N+1}\right) ^{4}}\left( \frac{h}{M^{1/2}}+\frac{h_{\ast }}{%
M_{\ast }^{1/2}}-\frac{h^{\prime }}{\left( M^{\prime }\right) ^{1/2}}-\frac{%
h_{\ast }^{\prime }}{\left( M_{\ast }^{\prime }\right) ^{1/2}}\right) \\
&&\times \left( \frac{g}{M^{1/2}}+\frac{g_{\ast }}{M_{\ast }^{1/2}}-\frac{%
g^{\prime }}{\left( M^{\prime }\right) ^{1/2}}-\frac{g_{\ast }^{\prime }}{%
\left( M_{\ast }^{\prime }\right) ^{1/2}}\right) \,\mathrm{d}\widetilde{%
\mathbf{A}}\text{.}
\end{eqnarray*}
\end{lemma}

The following properties of the linearized collision operator $\mathcal{L}$
can be concluded.

\begin{proposition}
\label{PPLO}The linearized collision operator $\mathcal{L}$ is symmetric and
nonnegative%
\begin{equation*}
\left( \mathcal{L}h,g\right) =\left( h,\mathcal{L}g\right) \text{ and }%
\left( \mathcal{L}h,h\right) \geq 0\text{,}
\end{equation*}%
and the kernel of $\mathcal{L}$, $\ker \mathcal{L}$, is generated by%
\begin{equation*}
\left\{ M^{1/2},M^{1/2}\xi _{x},M^{1/2}\xi _{y},M^{1/2}\xi
_{z},M^{1/2}\left( m\left\vert \boldsymbol{\xi }\right\vert ^{2}+2\left\Vert 
\mathbf{J}\right\Vert _{1}\right) \right\} \text{.}
\end{equation*}
\end{proposition}

\subsection{Speed of sound and a related relation\label{SSSRR}}

Recall that the speed of sound is given by $c=\sqrt{\gamma k_{\mathrm{B}}T/m}
$ and introduce, for a Maxwellian $M=\left. M\right\vert _{\mathbf{u=0}}=%
\dfrac{nm^{3/2}\varphi }{\left( 2\pi \right) ^{3/2}\left( k_{\mathrm{B}%
}T\right) ^{\left( 5+2N\right) /2}}e^{-m\left\vert \boldsymbol{\xi }%
\right\vert ^{2}/\left( 2k_{\mathrm{B}}T\right) -\left\Vert \mathbf{J}%
\right\Vert _{1}/\left( k_{\mathrm{B}}T\right) }$ at rest,%
\begin{equation*}
\Omega =\dfrac{1}{\rho }\int_{\mathbb{R}^{3}\times \mathbb{R}%
_{+}^{N+1}}\left( \frac{m}{2}\left\vert \boldsymbol{\xi }\right\vert
^{2}+\left\Vert \mathbf{J}\right\Vert _{1}\right) ^{2}M\,\mathrm{d}%
\boldsymbol{\xi \,}\mathrm{d}\mathbf{J}\text{.}
\end{equation*}%
Recall that the restriction of the quadratic form $\left( \cdot ,\left( \xi
_{x}+u\right) \cdot \right) $ to the kernel of $\mathcal{L}$ is degenerate
if and only if $\left( g,\left( \xi _{x}+u\right) g\right) =0$ for some $%
g\in \ker \mathcal{L}$. We have the following proposition for the degeneracy
of the restriction of the quadratic form $\left( \cdot ,\left( \xi
_{x}+u\right) \cdot \right) $ to the kernel of $\mathcal{L}$. For a proof,
we refer to Appendix \ref{AA}.

\begin{proposition}
\label{PDVRQF}Let 
\begin{equation*}
M=\left. M\right\vert _{\mathbf{u=0}}=\dfrac{nm^{3/2}\varphi }{\left( 2\pi
\right) ^{3/2}\left( k_{\mathrm{B}}T\right) ^{\left( 5+2N\right) /2}}%
e^{-m\left\vert \boldsymbol{\xi }\right\vert ^{2}/\left( 2k_{\mathrm{B}%
}T\right) -\left\Vert \mathbf{J}\right\Vert _{1}/\left( k_{\mathrm{B}%
}T\right) }
\end{equation*}%
be a Maxwellian at rest. Then the degenerate values of $u$, with respect to
the restriction of the quadratic form $\left( \cdot ,\left( \xi
_{x}+u\right) \cdot \right) $ to the kernel of $\mathcal{L}$, i.e., the
values of $u$ such that $\left( g,\left( \xi _{x}+u\right) g\right) =0$ for
some $g\in \ker \mathcal{L}$, are%
\begin{eqnarray*}
u &=&0\text{ and }u=\pm \sqrt{\widetilde{\gamma }\dfrac{k_{\mathrm{B}}}{m}T}%
\text{, where} \\
\widetilde{\gamma } &=&\frac{2+\widetilde{S}}{\widetilde{S}}\text{, with }%
\widetilde{S}=\frac{2m^{2}}{k_{\mathrm{B}}^{2}T^{2}}\left( \dfrac{\Omega }{m}%
-e^{2}\right) \text{.}
\end{eqnarray*}
\end{proposition}

The non-zero degenerate values of $u$ are expected to be $u=\pm c$ for the
speed of sound $c=\sqrt{\gamma k_{\mathrm{B}}T/m}$ and therefore Proposition %
\ref{PDVRQF} argues for $\widetilde{\gamma }=\gamma $ or, equivalently, $%
\widetilde{S}=S$.

Now consider%
\begin{equation*}
\overline{M}=\overline{M}_{\mathrm{tr}}\overline{M}_{0}...\overline{M}_{N}%
\text{, }\overline{M}_{\mathrm{tr}}=e_{i}^{-m\left\vert \boldsymbol{\xi }%
\right\vert ^{2}/\left( 2k_{\mathrm{B}}T\right) }\text{, }\overline{M}%
_{i}=\varphi _{i}e^{-J_{i}/\left( k_{\mathrm{B}}T\right) }\text{, }i\in
\left\{ 0,...,N\right\} \text{,}
\end{equation*}%
and denote by 
\begin{equation*}
Z_{0}=Z=\left( 1,\overline{M}\right) \text{, }Z_{1}=\left( \frac{m}{2}%
\left\vert \boldsymbol{\xi }\right\vert ^{2}+\left\Vert \mathbf{J}%
\right\Vert _{1},\overline{M}\right) \text{, }Z_{2}=\left( \left( \frac{m}{2}%
\left\vert \boldsymbol{\xi }\right\vert ^{2}+\left\Vert \mathbf{J}%
\right\Vert _{1}\right) ^{2},\overline{M}\right) \text{.}
\end{equation*}%
Then%
\begin{equation*}
\widetilde{S}=\frac{2}{k_{\mathrm{B}}^{2}T^{2}}\frac{Z_{2}Z-Z_{1}^{2}}{Z^{2}}%
\text{.}
\end{equation*}%
Introduce%
\begin{eqnarray*}
Z_{0\mathrm{tr}} &=&(1,1)_{\mathrm{tr}}\text{, }Z_{1\mathrm{tr}}=\frac{m}{2}%
(1,\left\vert \boldsymbol{\xi }\right\vert ^{2})_{\mathrm{tr}}\text{, and }%
Z_{2\mathrm{tr}}=\frac{m^{2}}{4}(\left\vert \boldsymbol{\xi }\right\vert
^{2},\left\vert \boldsymbol{\xi }\right\vert ^{2})_{\mathrm{tr}}\text{,} \\
Z_{0i} &=&(1,1)_{i}\text{, }Z_{1i}=(1,J_{i})_{i}\text{ and }%
Z_{2i}=(1,J_{i}^{2})_{i}\text{ for }i\in \left\{ 0,...,N\right\} \text{,
where} \\
(f,g)_{\mathrm{tr}} &=&\int_{\mathbb{R}^{3}}fg\overline{M}_{\mathrm{tr}}%
\mathrm{d}\boldsymbol{\xi }\text{ and (}f,g)_{i}=\int_{0}^{\infty }fg%
\overline{M}_{i}\,\mathrm{d}J_{i}\text{ for }i\in \left\{ 0,...,N\right\} 
\text{,}
\end{eqnarray*}%
and note that 
\begin{equation*}
(\left\vert \boldsymbol{\xi }\right\vert ^{2},J_{i}\overline{M}%
)Z=(\left\vert \boldsymbol{\xi }\right\vert ^{2},\overline{M})(J_{i},%
\overline{M})\text{ and }(J_{i},J_{j}\overline{M})Z=(J_{i},\overline{M}%
)(J_{j},\overline{M})
\end{equation*}%
for $\left( i,j\right) \in \left\{ 0,...,N\right\} ^{2}$, $i\neq j$.
Moreover, for $l\in \left\{ 1,2\right\} $ and $i\in \left\{ 0,...,N\right\} $%
: 
\begin{equation*}
(\left( m\left\vert \boldsymbol{\xi }\right\vert ^{2}/2\right) ^{l},%
\overline{M})/Z=Z_{l\mathrm{tr}}/Z_{0\mathrm{tr}}\text{ and (}J_{i}^{l},%
\overline{M})/Z=Z_{li}/Z_{0i}\text{.}
\end{equation*}%
Then, with%
\begin{eqnarray*}
S_{\mathrm{tr}} &=&\frac{2}{k_{\mathrm{B}}^{2}T^{2}}\frac{Z_{2\mathrm{tr}%
}Z_{0\mathrm{tr}}-Z_{1\mathrm{tr}}^{2}}{Z_{0\mathrm{tr}}^{2}}=\frac{3m^{2}}{%
2k_{\mathrm{B}}^{2}T^{2}}\frac{(1,\xi _{x}^{4})_{\mathrm{tr}}Z_{0\mathrm{tr}%
}-(1,\xi _{x}^{2})_{\mathrm{tr}}^{2}}{Z_{0\mathrm{tr}}^{2}}=3\text{, and } \\
\mathbf{S} &\mathbf{=}&\left( S_{0},...,S_{N}\right) \text{, where }S_{i}=%
\frac{2}{k_{\mathrm{B}}^{2}T^{2}}\frac{Z_{2i}Z_{0i}-Z_{1i}^{2}}{Z_{0i}^{2}}%
\text{ for }i\in \left\{ 0,...,N\right\} \text{,}
\end{eqnarray*}%
we derive 
\begin{eqnarray*}
e &=&\frac{Z_{1}}{mZ}=\frac{Z_{1\mathrm{tr}}}{mZ_{0\mathrm{tr}}}%
+\sum_{i=0}^{N}\frac{Z_{1i}}{mZ_{0i}}=\frac{k_{\mathrm{B}}T}{2m}\left( 3+%
\frac{2}{k_{\mathrm{B}}T}\sum_{i=0}^{N}\frac{Z_{1i}}{Z_{0i}}\right) \text{
and} \\
\widetilde{S} &=&\frac{2}{k_{\mathrm{B}}^{2}T^{2}}\frac{Z_{2}Z-Z_{1}^{2}}{%
Z^{2}}=S_{\mathrm{tr}}+\left\Vert \mathbf{S}\right\Vert _{1}=3+\frac{2}{k_{%
\mathrm{B}}^{2}T^{2}}\sum_{i=0}^{N}\frac{Z_{2i}Z_{0i}-Z_{1i}^{2}}{Z_{0i}^{2}}%
\text{.}
\end{eqnarray*}%
We summarize in the following.

\begin{proposition}
Assume that $Z_{0i}=\left( 1,1\right) _{i}$, $Z_{1i}=\left( 1,J_{i}\right)
_{i}$ and $Z_{2i}=\left( 1,J_{i}^{2}\right) _{i}$ \ are defined as above for 
$i\in \left\{ 0,...,N\right\} $. Then 
\begin{eqnarray*}
e &=&\frac{k_{\mathrm{B}}T}{2m}\left( 3+\delta \right) \text{, where }\delta
=\sum_{i=0}^{N}\delta _{i}\text{, with }\delta _{i}=\frac{2}{k_{\mathrm{B}}T}%
\frac{Z_{1i}}{Z_{0i}}\text{, and} \\
\widetilde{S} &=&3+\sum_{i=0}^{N}S_{i}\text{, with }S_{i}=\frac{2}{k_{%
\mathrm{B}}^{2}T^{2}}\frac{Z_{2i}Z_{0i}-Z_{1i}^{2}}{Z_{0i}^{2}}\text{.}
\end{eqnarray*}
\end{proposition}

Note that the expression for the number of internal degrees of freedom here
is just a slight rephrasing of the expression $\left( \ref{NIDF}\right) $,
and that it gives an explicit expression for the number of internal degrees
of freedom as a function of the temperature $T$ for weight functions $%
\varphi _{0},...,\varphi _{N}$.

\begin{remark}
\label{RTI}If $\varphi _{i}=\varphi _{i}\left( J_{i}\right) $ is independent
of temperature $T$, then 
\begin{equation*}
\frac{\mathrm{d}Z_{ji}}{\mathrm{d}T}=\frac{Z_{j+1i}}{k_{\mathrm{B}}T^{2}}%
\text{ for }j\in \left\{ 0,1,...\right\} \text{,}
\end{equation*}%
and hence%
\begin{equation*}
\delta _{i}=2T\frac{\mathrm{d}}{\mathrm{d}T}\left( \ln Z_{0i}\right) \text{
and }S_{i}=\frac{\mathrm{d}\left( T\delta _{i}\right) }{\mathrm{d}T}\text{.}
\end{equation*}
\end{remark}

\section{Discrete set of internal energies\label{SDIE}}

In this section, we assume that $J_{i}\in \mathcal{I}$ for some $i\in
\left\{ 0,...,N\right\} $, where $\mathcal{I}$ can be a finite set $\mathcal{%
I}=\left\{ I_{1},...,I_{N_{i}}\right\} $ or a countably infinite set $%
\mathcal{I}=\left\{ I_{1},I_{2},...\right\} $; in the latter case we put $%
N_{i}=\infty $. Then $f=\left. f\right\vert _{J_{i}\in \mathcal{I}}$ and in
the inner product $\left( \ref{IP}\right) $, the collision operator $\left( %
\ref{CO}\right) $, etc., $\mathrm{d}J_{i}$, $\mathrm{d}J_{i\ast }$, $\mathrm{%
d}J_{i}^{\prime }$, and $\mathrm{d}J_{i\ast }^{\prime }$ must be multiplied
by the factors $\sum_{j=1}^{N_{i}}\boldsymbol{\delta }_{1}\left(
J_{i}-I_{j}\right) $, $\sum_{j=1}^{N_{i}}\boldsymbol{\delta }_{1}\left(
J_{i\ast }-I_{j}\right) $, $\sum_{j=1}^{N_{i}}\boldsymbol{\delta }_{1}\left(
J_{i}^{\prime }-I_{j}\right) $, and $\sum_{j=1}^{N_{i}}\boldsymbol{\delta }%
_{1}\left( J_{i\ast }^{\prime }-I_{j}\right) $, respectively.

The factor $M_{i}$ of a Maxwellian distribution becomes of the form%
\begin{equation*}
M_{i}=\left( M_{i1},...,M_{iN_{i}}\right) \text{, where }M_{ij}=\frac{%
\varphi _{j}}{Z_{0i}}e^{-I_{j}/\left( k_{\mathrm{B}}T\right) }\text{ for }%
j\in \left\{ 1,...,N_{i}\right\} \text{,}
\end{equation*}%
where the partition (normalization) function is%
\begin{equation*}
Z_{0i}=\sum_{k=1}^{N_{i}}\varphi _{k}e^{-I_{k}/\left( k_{\mathrm{B}}T\right)
}\text{.}
\end{equation*}%
Then%
\begin{equation*}
\delta _{i}=\frac{2}{k_{\mathrm{B}}T}\frac{Z_{1i}}{Z_{0i}}=\frac{%
2\sum\limits_{j=1}^{N_{i}}\varphi _{j}\dfrac{I_{j}}{k_{\mathrm{B}}T}%
e^{-I_{j}/\left( k_{\mathrm{B}}T\right) }}{\sum\limits_{j=1}^{N_{i}}\varphi
_{j}e^{-I_{j}/\left( k_{\mathrm{B}}T\right) }}\text{, where }%
Z_{ki}=\sum_{j=1}^{N_{i}}\varphi _{j}I_{j}^{k}e^{-I_{j}/\left( k_{\mathrm{B}%
}T\right) }\text{,}
\end{equation*}%
and%
\begin{equation*}
S_{i}=\frac{2}{k_{\mathrm{B}}^{2}T^{2}}\frac{Z_{0i}Z_{2i}-Z_{1i}^{2}}{%
Z_{0i}^{2}}=2\frac{\sum\limits_{j=1}^{N_{i}}\varphi _{j}\dfrac{I_{j}^{2}}{%
\left( k_{\mathrm{B}}T\right) ^{2}}e^{-I_{j}/\left( k_{\mathrm{B}}T\right) }%
}{\sum\limits_{j=1}^{N_{i}}\varphi _{j}e^{-I_{j}/\left( k_{\mathrm{B}%
}T\right) }}-\frac{\delta _{i}^{2}}{2}\text{.}
\end{equation*}

By Remark \ref{RTI}, $S_{i}=\dfrac{\mathrm{d}\left( T\delta _{i}\right) }{%
\mathrm{d}T}$ if $\varphi _{i}$ is independent of temperature $T$. Now we
consider, motivated by the vibrational energy for molecules modeled by a
harmonic oscillator, the particular case 
\begin{equation*}
I_{j}=\Theta _{\mathrm{v}i}k_{\mathrm{B}}\left( j-1\right) \text{, where }%
\Theta _{\mathrm{v}i}>0\text{, and }\varphi _{1}=...=\varphi _{N_{i}}=1\text{%
.}
\end{equation*}%
Here $\Theta _{\mathrm{v}i}$ denotes the characteristic vibrational
temperature of the harmonic oscillator. In the case of several harmonic
oscillators, we will obtain several internal energies of this type, e.g., if 
$J_{0}$ accounts for the rotational part of the internal energy, and there
are $N$ harmonic oscillators, $\Theta _{\mathrm{v}i}$ will denote the
characteristic vibrational temperature of the $i$'th harmonic oscillator for 
$i\in \left\{ 1,...,N\right\} $. Then the components of $M_{i}$ will be of
the form 
\begin{equation*}
M_{ij}=\frac{e^{-\left( j-1\right) \Theta _{\mathrm{v}i}/T}}{%
\sum_{k=0}^{N_{i}-1}e^{-k\Theta _{\mathrm{v}i}/T}}=\frac{1-e^{-\Theta _{%
\mathrm{v}i}/T}}{1-e^{-N_{i}\Theta _{\mathrm{v}i}/T}}e^{-\left( j-1\right)
\Theta _{\mathrm{v}i}/T}\text{ for }j\in \left\{ 1,...,N_{i}\right\} \text{.}
\end{equation*}

For a harmonic oscillator, we obtain the following identities.

\begin{proposition}
\label{PDIE}Let 
\begin{equation*}
I_{j}=\Theta _{\mathrm{v}i}k_{\mathrm{B}}\left( j-1\right) \text{, where }%
\Theta _{\mathrm{v}i}>0\text{, and }\varphi _{1}=...=\varphi _{N_{i}}=1\text{%
.}
\end{equation*}%
Then%
\begin{eqnarray*}
\delta _{i} &=&\frac{2}{k_{\mathrm{B}}T}\frac{Z_{1i}}{Z_{0i}}=\frac{2\Theta
_{\mathrm{v}i}}{T\left( e^{\Theta _{\mathrm{v}i}/T}-1\right) }\left( 1-N_{i}%
\frac{e^{\Theta _{\mathrm{v}i}/T}-1}{e^{N_{i}\Theta _{\mathrm{v}i}/T}-1}%
\right) \\
&\rightarrow &\frac{2\Theta _{\mathrm{v}i}}{T\left( e^{\Theta _{\mathrm{v}%
i}/T}-1\right) }\text{ as }N_{i}\rightarrow \infty
\end{eqnarray*}%
and%
\begin{eqnarray*}
S_{i} &=&\frac{\mathrm{d}}{\mathrm{d}T}\left( T\delta _{i}\right) =\frac{%
2\Theta _{\mathrm{v}i}^{2}}{T^{2}}\left( \frac{e^{\Theta _{\mathrm{v}i}/T}}{%
\left( e^{\Theta _{\mathrm{v}i}/T}-1\right) ^{2}}-N_{i}^{2}\frac{%
e^{N_{i}\Theta _{\mathrm{v}i}/T}}{\left( e^{N_{i}\Theta _{\mathrm{v}%
i}/T}-1\right) ^{2}}\right) \\
&\rightarrow &\frac{2\Theta _{\mathrm{v}i}^{2}e^{\Theta _{\mathrm{v}i}/T}}{%
T^{2}\left( e^{\Theta _{\mathrm{v}i}/T}-1\right) ^{2}}\text{ as }%
N_{i}\rightarrow \infty \text{.}
\end{eqnarray*}
\end{proposition}

For a proof, we refer to Appendix \ref{AB}.

\section{Weight functions with factors of power-law and exponential form 
\label{SWFPLF}}

In this section, we consider weight functions of the form%
\begin{eqnarray*}
\varphi &=&\varphi \left( \mathbf{J}\right) =\left( k_{\mathrm{B}}T\right)
^{N+1}\prod_{i=0}^{N}\frac{\theta _{i}^{\alpha _{i}}}{\Gamma \left( \alpha
_{i}\right) }J_{i}^{\alpha _{i}-1}e^{-\theta _{i}J_{i}+J_{i}/\left( k_{%
\mathrm{B}}T\right) }\text{, where } \\
\boldsymbol{\alpha } &=&\left( \alpha _{0},...,\alpha _{N}\right) \in \left(
0,\infty \right) ^{N+1}\text{ and }\boldsymbol{\theta }=\left( \theta
_{0},...,\theta _{N}\right) \in \left( 0,\infty \right) ^{N+1}\text{.}
\end{eqnarray*}%
Here $\alpha _{i}$ might depend on the temperature $T$ for some $i\in
\left\{ 0,...,N\right\} $, while $\theta _{i}=\theta _{i}\left( T\right) $
depends on $T$ for all $i\in \left\{ 0,...,N\right\} $. Moreover, one can
see that if the weight functions $\varphi =\varphi \left( \mathbf{J}\right) $
are normalized or not will not affect the collision operator and we will
therefore consider weight functions of the form%
\begin{equation*}
\varphi =\varphi \left( \mathbf{J}\right) =\prod_{i=0}^{N}J_{i}^{\alpha
_{i}-1}e^{-\theta _{i}J_{i}+J_{i}/\left( k_{\mathrm{B}}T\right) }
\end{equation*}%
from here on.

\subsection{Fundamental relations\label{SFR}}

The Maxwellian distributions are of the form 
\begin{eqnarray*}
M &=&M_{\mathrm{tr}}\prod_{i=0}^{N}M_{i}\text{, with }M_{\mathrm{tr}}=\dfrac{%
nm^{3/2}}{\left( 2\pi k_{\mathrm{B}}T\right) ^{3/2}}e^{-m\left\vert 
\boldsymbol{\xi }-\mathbf{u}\right\vert ^{2}/\left( 2k_{\mathrm{B}}T\right) }%
\text{ and } \\
\text{ }M_{i} &=&\dfrac{\theta _{i}^{\alpha _{i}}J_{i}^{\alpha _{i}-1}}{%
\Gamma \left( \alpha _{i}\right) }e^{-\theta _{i}J_{i}}\text{ for }i\in
\left\{ 0,...,N\right\} \text{.}
\end{eqnarray*}%
Note that $M_{i}\rightarrow \boldsymbol{\delta }_{1}\left( J_{i}\right) $ as 
$T\rightarrow 0^{+}$ in the weak sense. Indeed, observe that 
\begin{equation*}
M_{i}=\dfrac{1}{T}\,\eta \!\!\left( \dfrac{J_{i}}{T}\right) \text{, with }%
\int_{0}^{\infty }\eta \!\left( J_{i}\right) \,\mathrm{d}J_{i}=1\text{, for }%
\eta \!\left( J_{i}\right) =\dfrac{\theta _{i}^{\alpha _{i}}T^{\alpha
_{i}}J_{i}^{\alpha _{i}-1}}{\Gamma \left( \alpha _{i}\right) }e^{-\theta
_{i}TJ_{i}}\text{.}
\end{equation*}

Since, for $i\in \left\{ 0,...,N\right\} $ 
\begin{equation*}
Z_{1i}=\left( 1,J_{i}\right) _{i}=\frac{\alpha _{i}}{\theta _{i}}Z_{0i}\text{
and }Z_{2i}=\left( 1,J_{i}^{2}\right) _{i}=\frac{\alpha _{i}+1}{\theta _{i}}%
Z_{1i}=\frac{\alpha _{i}^{2}+\alpha _{i}}{\theta _{i}^{2}}Z_{0i}\text{, }
\end{equation*}%
we obtain%
\begin{equation*}
S_{i}=\frac{2}{k_{\mathrm{B}}^{2}T^{2}}\frac{Z_{2i}Z_{0i}-Z_{1i}^{2}}{%
Z_{0i}^{2}}=\frac{2}{k_{\mathrm{B}}^{2}T^{2}}\frac{\alpha _{i}}{\theta
_{i}^{2}}
\end{equation*}%
and, consequently,%
\begin{equation*}
\widetilde{S}=\frac{2}{k_{\mathrm{B}}^{2}T^{2}}\frac{Z_{2}Z-Z_{1}^{2}}{Z^{2}}%
=3+\frac{2}{k_{\mathrm{B}}^{2}T^{2}}\sum_{i=0}^{N}\frac{\alpha _{i}}{\theta
_{i}^{2}}\text{.}
\end{equation*}%
Moreover, the specific internal energy equals%
\begin{equation*}
e=\frac{Z_{1}}{mZ}=\frac{k_{\mathrm{B}}T}{m}\left( \frac{3}{2}+\frac{1}{2}%
\frac{2}{k_{\mathrm{B}}T}\sum_{i=0}^{N}\frac{\alpha _{i}}{\theta _{i}}%
\right) =\frac{k_{\mathrm{B}}T}{m}\left( \frac{3}{2}+\frac{1}{2}%
\sum_{i=0}^{N}\delta _{i}\right) \text{,}
\end{equation*}%
where the total number of internal degrees of freedom is%
\begin{equation*}
\delta =\sum_{i=0}^{N}\delta _{i}\text{, with }\delta _{i}=\delta _{i}(T)=%
\frac{2}{k_{\mathrm{B}}T}\frac{\alpha _{i}}{\theta _{i}}\text{ for }i\in
\left\{ 0,...,N\right\} \text{. }
\end{equation*}%
Identifying the expressions for $S$ and $\widetilde{S}$ we obtain the
following expressions for the specific heat at constant volume%
\begin{eqnarray*}
c_{V} &=&\frac{k_{\mathrm{B}}}{2m}S=\frac{3k_{\mathrm{B}}}{2m}+\frac{k_{%
\mathrm{B}}}{2m}\sum_{i=0}^{N}S_{i}=\frac{3k_{\mathrm{B}}}{2m}+\frac{1}{mk_{%
\mathrm{B}}T^{2}}\sum_{i=0}^{N}\frac{\alpha _{i}}{\theta _{i}^{2}}\text{ and 
} \\
c_{V} &=&\frac{\mathrm{d}e}{\mathrm{d}T}=\frac{3k_{\mathrm{B}}}{2m}+\frac{k_{%
\mathrm{B}}}{2m}\sum_{i=0}^{N}\left( T\delta _{i}\right) ^{\prime }=\frac{%
3k_{\mathrm{B}}}{2m}+\frac{1}{m}\sum_{i=0}^{N}\left( \frac{\alpha _{i}}{%
\theta _{i}}\right) ^{\prime }\text{.}
\end{eqnarray*}%
Consequently, for $i\in \left\{ 0,...,N\right\} $ we have the following
relations for the part $c_{Vi}$ of the specific heat at constant volume
induced by the internal energy $J_{i}$ 
\begin{equation*}
c_{Vi}=\frac{k_{\mathrm{B}}}{2m}S_{i}=\frac{k_{\mathrm{B}}}{2m}\left(
T\delta _{i}\right) ^{\prime }\text{,}
\end{equation*}%
and hence%
\begin{equation*}
\left( T\delta _{i}\right) ^{\prime }=S_{i}=\frac{2}{k_{\mathrm{B}}^{2}T^{2}}%
\frac{\alpha _{i}}{\theta _{i}^{2}}\text{ or }\frac{\alpha _{i}}{k_{\mathrm{B%
}}T^{2}}=\theta _{i}^{2}\left( \frac{\alpha _{i}}{\theta _{i}}\right)
^{\prime }=\alpha _{i}^{\prime }\theta _{i}-\alpha _{i}\theta _{i}^{\prime }%
\text{.}
\end{equation*}

\begin{proposition}
\label{PRS}Let $i\in \left\{ 0,...,N\right\} \ $and assume that $\widetilde{%
\gamma }=\gamma $ or equivalently $\widetilde{S}=S$. Furthermore, assume
that $\delta _{i}$ does not vanish as $T\rightarrow \infty $. Then $\alpha
_{i}$ does not depend on $T$ if and only if $\alpha _{i}=\delta _{i}/2$ and $%
\theta _{i}=1/\left( k_{\mathrm{B}}T\right) $ or if and only if%
\begin{equation*}
\varphi _{i}=J_{i}^{\delta _{i}/2-1}\text{ and }M_{i}=\dfrac{J_{i}^{\delta
_{i}/2-1}}{\Gamma \left( \delta _{i}/2\right) (k_{\mathrm{B}}T)^{\delta
_{i}/2}}e^{-J_{i}/(k_{\mathrm{B}}T)}\text{.}
\end{equation*}%
Moreover, in this case 
\begin{equation*}
S_{i}=\dfrac{\mathrm{d}\left( T\delta _{i}\right) }{\mathrm{d}T}=\delta _{i}%
\text{.}
\end{equation*}
\end{proposition}

\begin{proof}
If $\alpha _{i}$ does not depend on $T$, then $\theta _{i}^{\prime
}=-1/\left( k_{\mathrm{B}}T^{2}\right) $, and hence $\theta _{i}=1/\left( k_{%
\mathrm{B}}T\right) $ (otherwise, $\delta _{i}\rightarrow 0$ as $%
T\rightarrow \infty $) and consequently $\delta _{i}/2=\alpha _{i}/\left(
\theta _{i}k_{\mathrm{B}}T\right) =\alpha _{i}$. On the other hand, if $%
\theta _{i}=1/\left( k_{\mathrm{B}}T\right) $ then $\alpha _{i}^{\prime }=0$
and therefore $\alpha _{i}=\delta _{i}/2$ is constant.
\end{proof}

For a calorically perfect gas---as the number of rotational degrees of
freedom is constant---this can be motivated for the rotational part of the
internal energy if the molecules are modeled as rigid rotors \cite{BBCG-26}.
Then $\varphi _{i}=J_{i}^{\delta _{i}/2-1}$ is viewed as the density of
states; $\varphi _{i}\mathrm{d}J_{i}$ representing the number of different
internal states between $J_{i}$ and $J_{i}+\mathrm{d}J_{i}$. On the other
hand, for the vibrational part of the internal energy matters may change.
Therefore, we consider the following proposition for the general case.

\begin{proposition}
\label{PCC}Let $i\in \left\{ 0,...,N\right\} $ and assume that $\widetilde{%
\gamma }=\gamma $ or equivalently $\widetilde{S}=S$. Then 
\begin{equation*}
\alpha _{i}=\dfrac{\delta _{i}^{2}}{2\left( T\delta _{i}\right) ^{\prime }}=%
\dfrac{\delta _{i}^{2}}{c_{Vi}}\dfrac{k_{\mathrm{B}}}{4m}\text{ and }\theta
_{i}=\dfrac{\delta _{i}}{k_{\mathrm{B}}T\left( T\delta _{i}\right) ^{\prime }%
}=\dfrac{1}{2m}\dfrac{\delta _{i}}{Tc_{Vi}}
\end{equation*}%
or 
\begin{eqnarray*}
\!\!\!\!\!\!\!\!\! &&\varphi _{i}=J_{i}^{\delta _{i}^{2}/\left( 2\left(
T\delta _{i}\right) ^{\prime }\right) -1}e^{-\delta _{i}J_{i}/(k_{\mathrm{B}%
}T\left( T\delta _{i}\right) ^{\prime })+J_{i}/(k_{\mathrm{B}%
}T)}=J_{i}^{\delta _{i}^{2}/\left( 2\left( T\delta _{i}\right) ^{\prime
}\right) -1}e^{\delta _{i}^{\prime }J_{i}/(k_{\mathrm{B}}\left( T\delta
_{i}\right) ^{\prime })} \\
\!\!\!\!\!\!\!\!\! &&\text{and }M_{i}=\dfrac{\delta _{i}^{\delta
_{i}^{2}/\left( 2\left( T\delta _{i}\right) ^{\prime }\right) }J_{i}^{\delta
_{i}^{2}/\left( 2\left( T\delta _{i}\right) ^{\prime }\right) -1}}{\Gamma
\left( \delta _{i}^{2}/\left( 2\left( T\delta _{i}\right) ^{\prime }\right)
\right) (k_{\mathrm{B}}T\left( T\delta _{i}\right) ^{\prime })^{\delta
_{i}^{2}/\left( 2\left( T\delta _{i}\right) ^{\prime }\right) }}e^{-\delta
_{i}J_{i}/(k_{\mathrm{B}}T\left( T\delta _{i}\right) ^{\prime })}\text{.}
\end{eqnarray*}
\end{proposition}

\begin{proof}
The proposition follows directly by the relations%
\begin{equation*}
\left( T\delta _{i}\right) ^{\prime }=\frac{2}{k_{\mathrm{B}}^{2}T^{2}}\frac{%
\alpha _{i}}{\theta _{i}^{2}}=\frac{\delta _{i}^{2}}{2\alpha _{i}}\text{ and 
}\theta _{i}=\frac{2}{k_{\mathrm{B}}T}\frac{\alpha _{i}}{\delta _{i}}\text{.}
\end{equation*}
\end{proof}

We now consider the case of the vibrational part of the internal energy for
a harmonic oscillator.

\begin{corollary}
\label{CVS}Let $i\in \left\{ 0,...,N\right\} \ $and assume that $\widetilde{%
\gamma }=\gamma $ or equivalently $\widetilde{S}=S$. Furthermore, assume
that $\Theta _{\mathrm{v}i}>0$ does not depend on $T$.

Then $\delta _{i}=\dfrac{2\Theta _{\mathrm{v}i}}{T\left( e^{\Theta _{\mathrm{%
v}i}/T}-1\right) }$ and consequently $S_{i}=\dfrac{\mathrm{d}\left( T\delta
_{i}\right) }{\mathrm{d}T}=\dfrac{2\Theta _{\mathrm{v}i}^{2}e^{\Theta _{%
\mathrm{v}i}/T}}{T^{2}\left( e^{\Theta _{\mathrm{v}i}/T}-1\right) ^{2}}$ if
and only if $\alpha _{i}=e^{-\Theta _{\mathrm{v}i}/T}$ and $\theta _{i}=%
\dfrac{1-e^{-\Theta _{\mathrm{v}i}/T}}{\Theta _{\mathrm{v}i}k_{\mathrm{B}}}$
or if and only if 
\begin{eqnarray*}
\varphi _{i} &=&J_{i}^{e^{-\Theta _{\mathrm{v}i}/T}-1}e^{-\left(
1-e^{-\Theta _{\mathrm{v}i}/T}\right) J_{i}/(\Theta _{\mathrm{v}i}k_{\mathrm{%
B}})+J_{i}/(k_{\mathrm{B}}T)}\text{ and } \\
M_{i} &=&\dfrac{\left( 1-e^{-\Theta _{\mathrm{v}i}/T}\right) ^{e^{-\Theta _{%
\mathrm{v}i}/T}}J_{i}^{e^{-\Theta _{\mathrm{v}i}/T}-1}}{\Gamma \left(
e^{-\Theta _{\mathrm{v}i}/T}\right) (\Theta _{\mathrm{v}i}k_{\mathrm{B}%
})^{e^{-\Theta _{\mathrm{v}i}/T}}}e^{-\left( 1-e^{-\Theta _{\mathrm{v}%
i}/T}\right) J_{i}/(\Theta _{\mathrm{v}i}k_{\mathrm{B}})}\text{.}
\end{eqnarray*}%
Moreover, in this case 
\begin{equation*}
\alpha _{i}\rightarrow 1\text{ and }\theta _{i}\rightarrow \dfrac{1}{k_{%
\mathrm{B}}T}\text{ if }T\rightarrow \infty \text{,}
\end{equation*}%
and%
\begin{equation*}
\alpha _{i}\rightarrow 0\text{ and }\theta _{i}\rightarrow \dfrac{1}{\Theta
_{\mathrm{v}i}k_{\mathrm{B}}}\text{ if }T\rightarrow 0^{+}\text{.}
\end{equation*}
\end{corollary}

\begin{proof}
The first part follows directly by Proposition \ref{PCC}.

Moreover, $e^{-\Theta _{\mathrm{v}i}/T}\rightarrow 0$ if $T\rightarrow 0^{+}$
and if $T\rightarrow \infty $ then%
\begin{equation*}
\alpha _{i}=e^{-\Theta _{\mathrm{v}i}/T}\rightarrow e^{0}=1\text{ and }%
\theta _{i}=\dfrac{1-e^{-\Theta _{\mathrm{v}i}/T}}{\Theta _{\mathrm{v}i}k_{%
\mathrm{B}}}=\dfrac{1}{k_{\mathrm{B}}T}+O\left( T^{-2}\right) \text{.}
\end{equation*}
\end{proof}

The weight factor--not to be viewed as a density of state in this
case--approaches unity, and the Maxwellian factor $M_{i}$ becomes a
Boltzmann distribution $M_{i}=e^{-J_{i}/(k_{\mathrm{B}}T)}/(k_{\mathrm{B}}T)$
at the fully excited state ($\varphi _{i}\rightarrow 1$ as $T\rightarrow
\infty $), and, as already stated, $M_{i}\rightarrow \boldsymbol{\delta }%
_{1}\left( J_{i}\right) $ as $T\rightarrow 0^{+}$.

\subsection{Collision operator\label{SNF}}

We introduce (cf. Remark $\ref{RRC}$) the notation%
\begin{equation*}
\mathbf{J}_{i}=\left( 0,...,0,J_{i},...,J_{N}\right) \text{ for }i\in
\left\{ 0,...,N\right\} \ \text{ and }\mathbf{J}_{N+1}=\left( 0,...,0\right) 
\text{.}
\end{equation*}%
Notice that $\mathbf{J}_{0}=\mathbf{J}$. The corresponding indexing will be
used for any vector in $\mathbb{R}_{+}^{N+1}$. Now we introduce the
variables 
\begin{eqnarray*}
\mathbf{R} &=&(R_{0},...,R_{N})\text{, with } \\
R_{0} &=&R=\frac{m\left\vert \mathbf{g}^{\prime }\right\vert ^{2}}{4E}\text{
and }R_{i+1}=\frac{J_{i}^{\prime }+J_{i\ast }^{\prime }}{\left\Vert \mathbf{J%
}_{i}^{\prime }+\mathbf{J}_{i\ast }^{\prime }\right\Vert _{1}}\text{ for }%
i\in \left\{ 0,...,N-1\right\} \text{,}
\end{eqnarray*}%
and%
\begin{equation*}
\mathbf{r}=(r_{0},...,r_{N})\text{, with }r_{i}=\frac{J_{i}^{\prime }}{%
J_{i}^{\prime }+J_{i\ast }^{\prime }}\text{ for }i\in \left\{
0,...,N\right\} \text{.}
\end{equation*}%
Then%
\begin{eqnarray*}
1-R &=&\frac{\left\Vert \mathbf{J}^{\prime }+\mathbf{J}_{\ast }^{\prime
}\right\Vert _{1}}{E}\text{, }1-R_{i}=\frac{\left\Vert \mathbf{J}%
_{i}^{\prime }+\mathbf{J}_{i\ast }^{\prime }\right\Vert _{1}}{\left\Vert 
\mathbf{J}_{i-1}^{\prime }+\mathbf{J}_{i-1\ast }^{\prime }\right\Vert _{1}}%
\text{ for }i\in \left\{ 1,...,N\right\} \text{,} \\
&&\text{and }1-r_{i}=\frac{J_{i\ast }^{\prime }}{J_{i}^{\prime }+J_{i\ast
}^{\prime }}\text{ for }i\in \left\{ 0,...,N\right\} \text{.}
\end{eqnarray*}%
Moreover, with $R_{N+1}=1$,%
\begin{equation*}
\!\!\left\Vert \mathbf{J}_{i}^{\prime }+\mathbf{J}_{i\ast }^{\prime
}\right\Vert _{1}=E\prod_{j=0}^{i}\left( 1-R_{j}\right) \text{and }%
J_{i}^{\prime }+J_{i\ast }^{\prime }=R_{i+1}E\prod_{j=0}^{i}\left(
1-R_{j}\right) \text{for }i\in \left\{ 0,...,N\right\} \!\text{.}
\end{equation*}%
\begin{eqnarray}
\sigma &=&\sigma _{\mathrm{VHS}}=C\frac{E^{2\zeta }}{\Upsilon _{\mathrm{VHS}}%
}\left\vert \mathbf{g}\right\vert ^{\beta -1}\left\vert \mathbf{g}^{\prime
}\right\vert ^{\beta +1}\prod_{i=0}^{N}\frac{\varphi _{i}^{\prime }\varphi
_{i\ast }^{\prime }\left( J_{i}+J_{i\ast }\right) ^{\beta _{i}}\left(
J_{i}^{\prime }+J_{i\ast }^{\prime }\right) ^{\beta _{i}}}{e^{\left(
1/\left( k_{\mathrm{B}}T\right) -\theta _{i}\right) \left( J_{i}+J_{i\ast
}+J_{i}^{\prime }+J_{i\ast }^{\prime }\right) }}  \notag \\
&=&C\frac{E^{2\zeta }}{\Upsilon _{\mathrm{VHS}}}\frac{\left\vert \mathbf{g}%
\right\vert ^{\beta -1}\left\vert \mathbf{g}^{\prime }\right\vert ^{\beta +1}%
}{\varphi \varphi _{\ast }}\prod_{i=0}^{N}\left( J_{i}J_{i\ast
}J_{i}^{\prime }J_{i\ast }^{\prime }\right) ^{\alpha _{i}-1}\left(
J_{i}+J_{i\ast }\right) ^{\beta _{i}}\left( J_{i}^{\prime }+J_{i\ast
}^{\prime }\right) ^{\beta _{i}}\text{,}  \label{CSVHS}
\end{eqnarray}%
Now consider the variable hard sphere (like) cross sectionfor some positive
constant $C>0$, where $\zeta \in \mathbb{R}$, $\boldsymbol{\beta }=\left(
\beta _{0},...,\beta _{N}\right) \in \mathbb{R}_{+}^{N+1}$, and $\beta \in
\left( -3,\infty \right) $. The normalization factor $\Upsilon _{\mathrm{VHS}%
}$ is given by%
\begin{eqnarray*}
\Upsilon _{\mathrm{VHS}} &=&\frac{1}{8}\int_{\left( \mathbb{R}^{3}\times 
\mathbb{R}_{+}^{N+1}\right) ^{2}}E^{\zeta }\left\vert \mathbf{g}^{\prime
}\right\vert ^{\beta }\prod_{i=0}^{N}\frac{\varphi _{i}^{\prime }\varphi
_{i\ast }^{\prime }\left( J_{i}^{\prime }+J_{i\ast }^{\prime }\right)
^{\beta _{i}}}{e^{\left( 1/\left( k_{\mathrm{B}}T\right) -\theta _{i}\right)
\left( J_{i}^{\prime }+J_{i\ast }^{\prime }\right) }}\boldsymbol{\delta }%
_{3}(\mathbf{G}-\mathbf{G}^{\prime }) \\
&&\times \boldsymbol{\delta }_{1}(E-E^{\prime })\mathrm{d}\boldsymbol{\xi }%
^{\prime }\mathrm{d}\boldsymbol{\xi }_{\ast }^{\prime }\mathrm{d}\mathbf{J}%
^{\prime }\mathrm{d}\mathbf{J}_{\ast }^{\prime } \\
&=&\frac{E^{\zeta }}{4m}\int_{\mathbb{R}^{3}\times \mathbb{S}^{2}\times 
\mathbb{R}_{+}^{2N+3}}\left\vert \mathbf{g}^{\prime }\right\vert ^{\beta
+1}\prod_{i=0}^{N}\left( J_{i}^{\prime }J_{i\ast }^{\prime }\right) ^{\alpha
_{i}-1}\left( J_{i}^{\prime }+J_{i\ast }^{\prime }\right) ^{\beta _{i}}%
\boldsymbol{\delta }_{3}(\mathbf{G}-\mathbf{G}^{\prime }) \\
&&\times \boldsymbol{\delta }_{1}(\sqrt{\frac{4}{m}\left( E-\left\Vert 
\mathbf{J}^{\prime }+\mathbf{J}_{\ast }^{\prime }\right\Vert _{1}\right) }%
-\left\vert \mathbf{g}^{\prime }\right\vert )\mathbf{1}_{m\left\vert \mathbf{%
g}\right\vert ^{2}>4\Delta \mathbf{J}}\,\mathrm{d}\mathbf{G}^{\prime }%
\mathrm{d}\boldsymbol{\sigma \,}\,\mathrm{d}\left\vert \mathbf{g}^{\prime
}\right\vert \,\mathrm{d}\mathbf{J}^{\prime }\mathrm{d}\mathbf{J}_{\ast
}^{\prime }\text{, } \\
&=&E^{\zeta }\frac{\pi }{m}\int_{\mathbb{R}_{+}^{2N+3}}\left\vert \mathbf{g}%
^{\prime }\right\vert ^{\beta +1}\prod_{i=0}^{N}\left( J_{i}^{\prime
}J_{i\ast }^{\prime }\right) ^{\alpha _{i}-1}\left( J_{i}^{\prime }+J_{i\ast
}^{\prime }\right) ^{\beta _{i}}\mathbf{1}_{m\left\vert \mathbf{g}%
\right\vert ^{2}>4\Delta \mathbf{J}} \\
&&\times \boldsymbol{\delta }_{1}(\sqrt{\frac{4}{m}\left( E-\left\Vert 
\mathbf{J}^{\prime }+\mathbf{J}_{\ast }^{\prime }\right\Vert _{1}\right) }%
-\left\vert \mathbf{g}^{\prime }\right\vert )\,\mathrm{d}\left\vert \mathbf{g%
}^{\prime }\right\vert \,\mathrm{d}\mathbf{J}^{\prime }\mathrm{d}\mathbf{J}%
_{\ast }^{\prime }\text{, } \\
&&\text{where }\boldsymbol{\sigma }=\frac{\mathbf{g}^{\prime }}{\left\vert 
\mathbf{g}^{\prime }\right\vert }\text{.}
\end{eqnarray*}

We have the following proposition. For a proof, we refer to Appendix \ref{AC}%
.

\begin{proposition}
\label{PVHSNF}Assume that $\varphi =e^{\left\Vert \mathbf{J}\right\Vert
_{1}/\left( k_{\mathrm{B}}T\right) -\boldsymbol{\theta }\cdot \mathbf{J}%
}\prod_{i=0}^{N}J_{i}^{\alpha _{i}-1}$, where we denote $\boldsymbol{\alpha }%
=\left( \alpha _{0},...,\alpha _{N}\right) \in \left( 0,\infty \right)
^{N+1} $ and $\boldsymbol{\theta }=\left( \theta _{0},...,\theta _{N}\right)
\in \mathbb{R}_{+}^{N+1}$. Then for the variable hard sphere (like) cross
section $\left( \ref{CSVHS}\right) $ the normalization factor $\Upsilon
=\Upsilon _{\mathrm{VHS}}$ is given by 
\begin{equation}
\Upsilon _{\mathrm{VHS}}=\frac{C}{C_{\mathrm{VHS}}}\frac{\pi 4^{\left( \beta
+1\right) /2}}{m^{\left( \beta +3\right) /2+1}}E^{\zeta +\left( \beta
+1\right) /2+\left\Vert 2\boldsymbol{\alpha }+\boldsymbol{\beta }\right\Vert
_{1}}\text{,}  \label{NF1}
\end{equation}%
where 
\begin{equation}
C_{\mathrm{VHS}}=C\frac{\Gamma \left( \left\Vert 2\boldsymbol{\alpha }+%
\boldsymbol{\beta }\right\Vert _{1}+\left( \beta +3\right) /2\right) }{%
\Gamma \left( \left( \beta +3\right) /2\right) }\prod_{i=0}^{N}\frac{\Gamma
\left( 2\alpha _{i}\right) }{\Gamma ^{2}\left( \alpha _{i}\right) \Gamma
\left( 2\alpha _{i}+\beta _{i}\right) }\text{.}  \label{NF2}
\end{equation}
\end{proposition}

Note that $C_{\mathrm{VHS}}$ might depend on the temperature $T$, and so on $%
t$ and $\mathbf{x}$, if $\alpha _{i}$ depends on $T$ for some $i\in \left\{
0,...,N\right\} $.

The transition probability for the variable hard sphere like cross section $%
\left( \ref{CSVHS}\right) $ reads%
\begin{eqnarray}
&&W_{\mathrm{VHS}}=W_{\mathrm{VHS}}(\boldsymbol{\xi },\boldsymbol{\xi }%
_{\ast },\mathbf{J},\mathbf{J}_{\ast }\left\vert \boldsymbol{\xi }^{\prime },%
\boldsymbol{\xi }_{\ast }^{\prime },\mathbf{J}^{\prime },\mathbf{J}_{\ast
}^{\prime }\right. )  \notag \\
&=&\frac{C_{\mathrm{VHS}}}{4\pi }\frac{mE^{\zeta }}{4E^{2N+3}}%
\prod_{i=0}^{N}\left( J_{i}J_{i\ast }\frac{J_{i}^{\prime }}{E}\frac{J_{i\ast
}^{\prime }}{E}\right) ^{\alpha _{i}-1}\left( J_{i}+J_{i\ast }\right)
^{\beta _{i}}\left( \frac{J_{i}^{\prime }+J_{i\ast }^{\prime }}{E}\right)
^{\beta _{i}}\left\vert \mathbf{g}\right\vert ^{\beta }  \notag \\
&\times &\left( \frac{m\left\vert \mathbf{g}^{\prime }\right\vert }{4E}%
^{2}\right) ^{\left( \beta -1\right) /2}\boldsymbol{\delta }_{3}(\mathbf{G}-%
\mathbf{G}^{\prime })\boldsymbol{\delta }_{1}(\sqrt{\left\vert \mathbf{g}%
\right\vert ^{2}-\frac{4}{m}\Delta \mathbf{J}}-\left\vert \mathbf{g}^{\prime
}\right\vert )\mathbf{1}_{m\left\vert \mathbf{g}\right\vert ^{2}>4\Delta 
\mathbf{J}}  \notag \\
&=&\frac{C_{\mathrm{VHS}}}{4\pi }\frac{m}{4}\frac{E^{\zeta }}{E^{2N+3}}%
\left\vert \mathbf{g}\right\vert ^{\beta }R^{\left( \beta -1\right)
/2}\prod_{i=0}^{N}\left( J_{i}J_{i\ast }r_{i}\left( 1-r_{i}\right) \right)
^{\alpha _{i}-1}\left( J_{i}+J_{i\ast }\right) ^{\beta _{i}}  \label{TPVHS}
\\
&\times &\prod_{i=0}^{N}R_{i+1}^{2\alpha _{i}+\beta _{i}-2}\left(
1-R_{i}\right) ^{\left\Vert 2\boldsymbol{\alpha }_{i}+\boldsymbol{\beta }%
_{i}\right\Vert _{1}+2\left( i-N-1\right) }\boldsymbol{\delta }_{3}(\mathbf{G%
}-\mathbf{G}^{\prime })\boldsymbol{\delta }_{1}(\sqrt{\frac{4E}{m}R}%
-\left\vert \mathbf{g}^{\prime }\right\vert )\text{.}  \notag
\end{eqnarray}

\begin{remark}
A more general variable hard sphere (like) cross section is%
\begin{eqnarray*}
\sigma \!\!\! &=&\!\!\!\sigma _{\mathrm{GVHS}} \\
\!\!\! &=&\!\!\!C\frac{E^{2\zeta }}{\Upsilon _{\mathrm{GVHS}}}\left\vert 
\mathbf{g}\right\vert ^{\beta -1}\left\vert \mathbf{g}^{\prime }\right\vert
^{\beta +1}\prod_{i=0}^{N}\frac{\left( \varphi _{i}^{\prime }\varphi _{i\ast
}^{\prime }\right) ^{1-s_{i}}\left( J_{i}+J_{i\ast }\right) ^{\beta
_{i}}\left( J_{i}^{\prime }+J_{i\ast }^{\prime }\right) ^{\beta _{i}}}{%
\left( \varphi _{i}\varphi _{i\ast }\right) ^{s_{i}}e^{\left( 1-s_{i}\right)
\left( 1/\left( k_{\mathrm{B}}T\right) -\theta _{i}\right) \left(
J_{i}+J_{i\ast }+J_{i}^{\prime }+J_{i\ast }^{\prime }\right) }} \\
\!\!\! &=&\!\!\!C\frac{E^{2\zeta }}{\Upsilon _{\mathrm{GVHS}}}\frac{\left(
\left\vert \mathbf{g}\right\vert \left\vert \mathbf{g}^{\prime }\right\vert
\right) ^{\beta +1}}{\varphi \varphi _{\ast }\left\vert \mathbf{g}%
\right\vert ^{2}}\prod_{i=0}^{N}\left( J_{i}J_{i\ast }J_{i}^{\prime
}J_{i\ast }^{\prime }\right) ^{\alpha _{i}\left( 1-s_{i}\right)
+s_{i}-1}\left( \left( J_{i}+J_{i\ast }\right) \left( J_{i}^{\prime
}+J_{i\ast }^{\prime }\right) \right) ^{\beta _{i}}\!\!\!\text{,}
\end{eqnarray*}%
for some real numbers $s_{i}$, such that $0\leq s_{i}\leq 1$ for $i\in
\left\{ 0,...,N\right\} $, where%
\begin{eqnarray*}
\Upsilon _{\mathrm{GVHS}} &=&\frac{1}{8}\int_{\left( \mathbb{R}^{3}\times 
\mathbb{R}_{+}^{N+1}\right) ^{2}}E^{\zeta }\left\vert \mathbf{g}^{\prime
}\right\vert ^{\beta }\prod_{i=0}^{N}\frac{\left( \varphi _{i}^{\prime
}\varphi _{i\ast }^{\prime }\right) ^{1-s_{i}}\left( J_{i}^{\prime
}+J_{i\ast }^{\prime }\right) ^{\beta _{i}}}{e^{\left( 1-s_{i}\right) \left(
1/\left( k_{\mathrm{B}}T\right) -\theta _{i}\right) \left( J_{i}^{\prime
}+J_{i\ast }^{\prime }\right) }}\boldsymbol{\delta }_{3}(\mathbf{G}-\mathbf{G%
}^{\prime }) \\
&&\times \boldsymbol{\delta }_{1}(E-E^{\prime })\mathrm{d}\boldsymbol{\xi }%
^{\prime }\mathrm{d}\boldsymbol{\xi }_{\ast }^{\prime }\mathrm{d}\mathbf{J}%
^{\prime }\mathrm{d}\mathbf{J}_{\ast }^{\prime }\text{.}
\end{eqnarray*}%
Even if there might be (at least) mathematical reasons to consider non-zero
numbers $s_{i}$ in some cases, for the case of brevity we here restrict to
the cross section $\left( \ref{CSVHS}\right) $, where $s_{1}=...=s_{N}=0$.

Note that Prop. $\ref{PVHSNF}$, can be applied also for the normalization
factor $\Upsilon _{\mathrm{GVHS}}$, replacing $\alpha _{i}$ with $\alpha
_{i}\left( 1-s_{i}\right) +s_{i}$ for all $i\in \left\{ 0,...,N\right\} $ in
the expressions $\left( \ref{NF1}\right) $-$\left( \ref{NF2}\right) $.
\end{remark}

\subsection{Borgnakke-Larsen formulation in the multi-internal energy case 
\label{SBL}}

We have%
\begin{eqnarray*}
\mathrm{d}\boldsymbol{\xi }^{\prime }\mathrm{d}\boldsymbol{\xi }_{\ast
}^{\prime } &=&\left\vert \mathbf{g}^{\prime }\right\vert ^{2}\mathrm{d}%
\mathbf{G}^{\prime }\mathrm{d}\boldsymbol{\sigma \,}\,\mathrm{d\!}\left\vert 
\mathbf{g}^{\prime }\right\vert =\frac{4E}{m}R\boldsymbol{\,}\mathrm{d}%
\mathbf{G}^{\prime }\mathrm{d}\boldsymbol{\sigma \,}\,\mathrm{d\!}\left\vert 
\mathbf{g}^{\prime }\right\vert \,\text{ and} \\
\mathrm{d}\mathbf{J}^{\prime }\mathrm{d}\mathbf{J}_{\ast }^{\prime }
&=&E^{2N+2}(1-R)^{2N+1}\prod_{i=1}^{N}R_{i}\left( 1-R_{i}\right) ^{2\left(
N-i\right) +1}\mathrm{d}\mathbf{r}\,\mathrm{d}\mathbf{R}\text{.}
\end{eqnarray*}%
The latter equality is obtained by%
\begin{eqnarray*}
\mathrm{d}J_{i}^{\prime }\mathrm{d}J_{i\ast }^{\prime } &=&\mathrm{d}%
J_{i}^{\prime }\mathrm{d}(J_{i}^{\prime }+J_{i\ast }^{\prime })=\left(
J_{i}^{\prime }+J_{i\ast }^{\prime }\right) \mathrm{d}r_{i}\frac{%
J_{i}^{\prime }+J_{i\ast }^{\prime }}{R_{i+1}}\mathrm{d}R_{i+1} \\
&=&R_{i+1}E^{2}\prod_{j=0}^{i}\left( 1-R_{j}\right) ^{2}\mathrm{d}r_{i}%
\mathrm{d}R_{i+1}\text{ for }i\in \left\{ 0,...,N-1\right\} \text{, and} \\
\mathrm{d}J_{N}^{\prime }\mathrm{d}J_{N\ast }^{\prime } &=&\mathrm{d}%
J_{N}^{\prime }\mathrm{d}\left\Vert \mathbf{J}^{\prime }+\mathbf{J}_{\ast
}^{\prime }\right\Vert _{1}=\left( J_{N}^{\prime }+J_{N\ast }^{\prime
}\right) \mathrm{d}r_{N}E\,\mathrm{d}R \\
&=&E^{2}\prod_{j=0}^{N}\left( 1-R_{j}\right) \mathrm{d}r_{N}\mathrm{d}R\text{%
.}
\end{eqnarray*}%
We conclude with the following proposition.

\begin{proposition}
The Jacobian for the change of variables 
\begin{equation*}
\left( \boldsymbol{\xi }^{\prime },\boldsymbol{\xi }_{\ast }^{\prime },%
\mathbf{J}^{\prime },\mathbf{J}_{\ast }^{\prime }\right) \curvearrowright
\left( \mathbf{G}^{\prime },\,\left\vert \mathbf{g}^{\prime }\right\vert ,%
\boldsymbol{\sigma \,},\mathbf{r},\mathbf{R}\right)
\end{equation*}
is 
\begin{equation*}
\frac{\partial \!\left( \boldsymbol{\xi }^{\prime },\boldsymbol{\xi }_{\ast
}^{\prime },\mathbf{J}^{\prime },\mathbf{J}_{\ast }^{\prime }\right) }{%
\partial \!\left( \mathbf{G}^{\prime },\,\left\vert \mathbf{g}^{\prime
}\right\vert ,\boldsymbol{\sigma \,},\mathbf{r},\mathbf{R}\right) }=\frac{4}{%
m}E^{2N+3}\prod_{i=0}^{N}R_{i}\left( 1-R_{i}\right) ^{2\left( N-i\right) +1}.
\end{equation*}
\end{proposition}

Consequently, the collision operator for the variable hard sphere cross
section $\left( \ref{CSVHS}\right) $ can be transformed---see \cite{AB-26,
Be-26a} based on \cite{Be-23b} for the case of one (continuous) internal
energy variable---as%
\begin{eqnarray*}
Q_{\mathrm{VHS}}(f,f) &=&\int_{\left( \mathbb{R}^{3}\times \mathbb{R}%
_{+}^{N+1}\right) ^{3}}W_{\mathrm{VHS}}(\boldsymbol{\xi },\boldsymbol{\xi }%
_{\ast },\mathbf{J},\mathbf{J}_{\ast }\left\vert \boldsymbol{\xi }^{\prime },%
\boldsymbol{\xi }_{\ast }^{\prime },\mathbf{J}^{\prime },\mathbf{J}_{\ast
}^{\prime }\right. ) \\
&&\times \left( \frac{f^{\prime }f_{\ast }^{\prime }}{\varphi ^{\prime
}\varphi _{\ast }^{\prime }}-\frac{ff_{\ast }}{\varphi \varphi _{\ast }}%
\right) \,\mathrm{d}\boldsymbol{\xi }_{\ast }\mathrm{d}\boldsymbol{\xi }%
^{\prime }\mathrm{d}\boldsymbol{\xi }_{\ast }^{\prime }\mathrm{d}\mathbf{J}%
_{\ast }\mathrm{d}\mathbf{J}^{\prime }\mathrm{d}\mathbf{J}_{\ast }^{\prime }
\\
&=&\int_{\mathbb{R}^{3}\times \mathbb{R}_{+}^{N+1}\times \left[ 0,1\right]
^{2N+2}}B_{\mathrm{VHS}}\left( \frac{f^{\prime }f_{\ast }^{\prime }}{\varphi
^{\prime }\varphi _{\ast }^{\prime }}-\frac{ff_{\ast }}{\varphi \varphi
_{\ast }}\right) \mathrm{d}\boldsymbol{\xi }_{\ast }\mathrm{d}\mathbf{J}%
_{\ast }\mathrm{d}\mathbf{r}\,\mathrm{d}\mathbf{R}\text{,}
\end{eqnarray*}%
where%
\begin{eqnarray*}
B_{\mathrm{VHS}} &=&\frac{C_{\mathrm{VHS}}}{\widehat{\Upsilon }_{\mathrm{VHS}%
}}E^{\zeta }\left\vert \mathbf{g}\right\vert ^{\beta }R^{\left( \beta
+1\right) /2}\prod_{i=0}^{N}\left( 1-R_{i}\right) ^{\left\Vert 2\boldsymbol{%
\alpha }_{i}+\boldsymbol{\beta }_{i}\right\Vert _{1}-1}R_{i+1}^{2\alpha
_{i}+\beta _{i}-1} \\
&&\times \prod_{i=0}^{N}J_{i}^{\alpha _{i}-1}J_{i\ast }^{\alpha
_{i}-1}\left( J_{i}+J_{i\ast }\right) ^{\beta _{i}}\left( r_{i}\left(
1-r_{i}\right) \right) ^{\alpha _{i}-1}\text{,} \\
\varphi \varphi _{\ast } &=&e^{\left\Vert \mathbf{J+J}_{\ast }\right\Vert
_{1}/\left( k_{\mathrm{B}}T\right) -\boldsymbol{\theta }\cdot \left( \mathbf{%
J+J}_{\ast }\right) }\prod_{i=0}^{N}\left( J_{i}J_{i\ast }\right) ^{\alpha
_{i}-1}\text{, and } \\
\varphi ^{\prime }\varphi _{\ast }^{\prime } &=&e^{\left\Vert \mathbf{J}%
^{\prime }\mathbf{+J}_{\ast }^{\prime }\right\Vert _{1}/\left( k_{\mathrm{B}%
}T\right) -\boldsymbol{\theta }\cdot \left( \mathbf{J}^{\prime }\mathbf{+J}%
_{\ast }^{\prime }\right) }\prod_{i=0}^{N}\left( J_{i}^{\prime }J_{i\ast
}^{\prime }\right) ^{\alpha _{i}-1} \\
&=&E^{2\left( \left\Vert \boldsymbol{\alpha }\right\Vert _{1}-N-1\right)
}e^{(1-R)E/\left( k_{\mathrm{B}}T\right) }\prod_{i=0}^{N}\left( r_{i}\left(
1-r_{i}\right) R_{i+1}^{2}\right) ^{\alpha _{i}-1} \\
&&\times \prod_{i=0}^{N}\left( 1-R_{i}\right) ^{2\left( \left\Vert 
\boldsymbol{\alpha }_{i}\right\Vert _{1}+i-N-1\right) }e^{-\theta
_{i}R_{i+1}E\prod_{j=0}^{i}\left( 1-R_{j}\right) }\text{.}
\end{eqnarray*}%
This is a multi-internal energy variant of the Borgnakke-Larsen form of the
collision operator for one (continuous) internal energy variable; see, e.g., 
\cite{BDLP-94, GP-23}.

\section{Fundamental rigid rotator model with decoupled rotational and
vibrational internal energies\label{SEERV}}

We now consider the particular case of rigid molecules, assuming that the
polyatomicity is modeled by two continuous internal energy variables, one, $%
J_{0}=I$, for the rotational part, and another one, $J_{1}=J$, for the
vibrational part of the internal energy.

We assume that the rotational part of the number of internal degrees of
freedom $\delta _{0}=\delta _{\mathrm{rt}}$ (or the specific heats) is
temperature independent, and then, see Prop. $\ref{PRS}$, 
\begin{equation*}
\varphi _{0}=\varphi _{\mathrm{rt}}=I^{\delta _{\mathrm{rt}}/2-1}\text{ and }%
M_{0}=M_{\mathrm{rt}}=\dfrac{I^{\delta _{\mathrm{rt}}/2-1}}{\Gamma \left(
\delta _{\mathrm{rt}}/2\right) (k_{\mathrm{B}}T)^{\delta _{\mathrm{rt}}/2}}%
e^{-I/(k_{\mathrm{B}}T)}\text{.}
\end{equation*}%
In the fully excited state the rotational part of the number of internal
degrees of freedom is two, $\delta _{\mathrm{rt}}=2$, for linear molecules,
and three, $\delta _{\mathrm{rt}}=3$, for nonlinear molecules. The
vibrational part of the internal energy we do model by the continuous
variant of a harmonic oscillator, see Corollary $\ref{CVS}$, and then%
\begin{eqnarray*}
\delta _{1} &=&\delta _{\mathrm{vb}}=\dfrac{2\Theta _{\mathrm{v}}}{T\left(
e^{\Theta _{\mathrm{v}}/T}-1\right) }\text{, } \\
\varphi _{1} &=&\varphi _{\mathrm{vb}}=e^{J/\left( k_{\mathrm{B}}T\right)
}e^{-\left( 1-e^{-\Theta _{\mathrm{v}}/T}\right) J/(\Theta _{\mathrm{v}}k_{%
\mathrm{B}})}J^{e^{-\Theta _{\mathrm{v}}/T}-1}\text{, and } \\
M_{1} &=&M_{\mathrm{vb}}=\dfrac{\left( 1-e^{-\Theta _{\mathrm{v}}/T}\right)
^{e^{-\Theta _{\mathrm{v}}/T}}J^{e^{-\Theta _{\mathrm{v}}/T}-1}}{\Gamma
\left( e^{-\Theta _{\mathrm{v}}/T}\right) (\Theta _{\mathrm{v}}k_{\mathrm{B}%
})^{e^{-\Theta _{\mathrm{v}}/T}}}e^{-\left( 1-e^{-\Theta _{\mathrm{v}%
}/T}\right) J/(\Theta _{\mathrm{v}}k_{\mathrm{B}})}\text{,}
\end{eqnarray*}%
where $\Theta _{\mathrm{v}}$ denotes the characteristic vibrational
temperature of the harmonic oscillator. For a more general model we could
add additional variabels for the vibrational part of the internal energy,
aligning different characteristic vibrational temperatures for each
variable, but for brevity we restrict here to one variable for the
vibrational part.

By introducing several continuous internal energy variables for the
vibrational part of the internal energy, we may consider the case of several
harmonic oscillators, with different characteristic vibrational
temperatures. However, for the sake of brevity, we proceed with one variable
for the vibrational part here.

\subsection{Standard inelastic collisions \label{SIC}}

In this section, we consider the case of what we will call standard
(inelastic) collisions. In a standard collision, there is an exchange of
energy between the kinetic mode and both of the (rotational and vibrational)
internal energy modes.

Then the momentum and total energy conservations read%
\begin{eqnarray*}
\boldsymbol{\xi }+\boldsymbol{\xi }_{\ast } &=&\boldsymbol{\xi }^{\prime }+%
\boldsymbol{\xi }_{\ast }^{\prime }\text{,} \\
\frac{m}{2}\left\vert \boldsymbol{\xi }\right\vert ^{2}+\frac{m}{2}%
\left\vert \boldsymbol{\xi }_{\ast }\right\vert ^{2}+I+I_{\ast }+J+J_{\ast }
&=&\frac{m}{2}\left\vert \boldsymbol{\xi }^{\prime }\right\vert ^{2}+\frac{m%
}{2}\left\vert \boldsymbol{\xi }_{\ast }^{\prime }\right\vert ^{2}+I^{\prime
}+I_{\ast }^{\prime }+J^{\prime }+J_{\ast }^{\prime }\text{.}
\end{eqnarray*}%
The energy conservation can also be expressed through conservation of the
total energy in the center of mass frame%
\begin{equation*}
E:=\frac{m}{4}\left\vert \mathbf{g}\right\vert ^{2}+I+I_{\ast }+J+J_{\ast }=%
\frac{m}{4}\left\vert \mathbf{g}^{\prime }\right\vert ^{2}+I^{\prime
}+I_{\ast }^{\prime }+J^{\prime }+J_{\ast }^{\prime }=:E^{\prime }\text{.}
\end{equation*}

The number of internal degrees of freedom is given by%
\begin{equation}
\delta =\delta _{\mathrm{rt}}+\delta _{\mathrm{vb}}=\delta _{\mathrm{rt}}+%
\dfrac{2\Theta _{\mathrm{v}}}{T\left( e^{\Theta _{\mathrm{v}}/T}-1\right) }%
\text{,}  \label{DOF}
\end{equation}%
the specific internal energy by%
\begin{equation}
e=\frac{3+\delta }{2}\frac{k_{\mathrm{B}}}{m}T=\left( \frac{3+\delta _{%
\mathrm{rt}}}{2}T+\dfrac{\Theta _{\mathrm{v}}}{e^{\Theta _{\mathrm{v}}/T}-1}%
\right) \frac{k_{\mathrm{B}}}{m}\text{,}  \label{SIE}
\end{equation}%
the specific heat at constant volume by%
\begin{equation}
c_{V}=\left( \frac{3+\delta _{\mathrm{rt}}}{2}+\dfrac{\Theta _{\mathrm{v}%
}^{2}e^{\Theta _{\mathrm{v}}/T}}{T^{2}\left( e^{\Theta _{\mathrm{v}%
}/T}-1\right) ^{2}}\right) \frac{k_{\mathrm{B}}}{m}\text{,}  \label{SHCV}
\end{equation}%
and the ratio of specific heats by 
\begin{equation}
\gamma =\frac{5+\delta _{\mathrm{rt}}+S_{\mathrm{vb}}}{3+\delta _{\mathrm{rt}%
}+S_{\mathrm{vb}}}\text{, with }S_{\mathrm{vb}}=\dfrac{2\Theta _{\mathrm{v}%
}^{2}e^{\Theta _{\mathrm{v}}/T}}{T^{2}\left( e^{\Theta _{\mathrm{v}%
}/T}-1\right) ^{2}}\text{.}  \label{RSH}
\end{equation}%
The Maxwellians are of the form%
\begin{eqnarray*}
M_{\mathrm{s}} &=&M_{\mathrm{tr}}M_{\mathrm{rt}}M_{\mathrm{vb}}=\dfrac{%
nm^{3/2}\left( \left( 1-e^{-\Theta _{\mathrm{v}}/T}\right) /\Theta _{\mathrm{%
v}}\right) ^{e^{-\Theta _{\mathrm{v}}/T}}I^{\delta _{\mathrm{rt}%
}/2-1}J^{e^{-\Theta _{\mathrm{v}}/T}-1}}{\left( 2\pi \right) ^{3/2}\Gamma
\left( \delta _{\mathrm{rt}}/2\right) \Gamma \left( e^{-\Theta _{\mathrm{v}%
}/T}\right) T^{\left( 3+\delta _{\mathrm{rt}}\right) /2}k_{\mathrm{B}%
}^{e^{-\Theta _{\mathrm{v}}/T}+\left( 3+\delta _{\mathrm{rt}}\right) /2}} \\
&&\times e^{-m\left\vert \boldsymbol{\xi }-\mathbf{u}\right\vert ^{2}/\left(
2k_{\mathrm{B}}T\right) -I/(k_{\mathrm{B}}T)-\left( 1-e^{-\Theta _{\mathrm{v}%
}/T}\right) J/(\Theta _{\mathrm{v}}k_{\mathrm{B}})}\text{.}
\end{eqnarray*}

Furthermore, for the variable hard sphere case, the collision operator
becomes%
\begin{equation*}
Q_{\mathrm{s}}(f,f)=\int_{\left( \mathbb{R}^{3}\times \mathbb{R}%
_{+}^{2}\right) ^{3}}W_{\mathrm{s}}\left( \frac{f^{\prime }f_{\ast }^{\prime
}}{\varphi ^{\prime }\varphi _{\ast }^{\prime }}-\frac{ff_{\ast }}{\varphi
\varphi _{\ast }}\right) \mathrm{d}\boldsymbol{\xi }_{\ast }\mathrm{d}%
\boldsymbol{\xi }^{\prime }\mathrm{d}\boldsymbol{\xi }_{\ast }^{\prime }%
\mathrm{d}I_{\ast }\mathrm{d}I^{\prime }\mathrm{d}I_{\ast }^{\prime }\mathrm{%
d}J_{\ast }\mathrm{d}J^{\prime }\mathrm{d}J_{\ast }^{\prime }\text{,}
\end{equation*}%
where 
\begin{eqnarray*}
\varphi \varphi _{\ast } &=&\left( II_{\ast }\right) ^{\delta _{\mathrm{rt}%
}/2-1}\left( JJ_{\ast }\right) ^{e^{-\Theta _{\mathrm{v}}/T}-1}e^{\left(
J+J_{\ast }\right) \left( 1/T-\left( 1-e^{-\Theta _{\mathrm{v}}/T}\right)
/\Theta _{\mathrm{v}}\right) /k_{\mathrm{B}}}\text{ and } \\
\varphi ^{\prime }\varphi _{\ast }^{\prime } &=&\left( I^{\prime }I_{\ast
}^{\prime }\right) ^{\delta _{\mathrm{rt}}/2-1}\left( J^{\prime }J_{\ast
}^{\prime }\right) ^{e^{-\Theta _{\mathrm{v}}/T}-1}e^{\left( J^{\prime
}+J_{\ast }^{\prime }\right) \left( 1/T-\left( 1-e^{-\Theta _{\mathrm{v}%
}/T}\right) /\Theta _{\mathrm{v}}\right) /k_{\mathrm{B}}}\text{.}
\end{eqnarray*}%
The transition probability $\left( \ref{TPVHS}\right) $ is given by%
\begin{eqnarray*}
W_{\mathrm{s}} &=&\frac{C_{\mathrm{s}}}{4\pi }\left( JJ_{\ast }\frac{%
J^{\prime }}{E}\frac{J_{\ast }^{\prime }}{E}\right) ^{e^{-\Theta _{\mathrm{v}%
}/T}-1}\left( J+J_{\ast }\right) ^{\beta _{\mathrm{vb}}}\left( \frac{%
J^{\prime }+J_{\ast }^{\prime }}{E}\right) ^{\beta _{\mathrm{vb}}}\frac{m}{4}%
E^{\zeta -5} \\
&&\times \left( II_{\ast }\frac{I^{\prime }}{E}\frac{I_{\ast }^{\prime }}{E}%
\right) ^{\delta _{\mathrm{rt}}/2-1}\left( I+I_{\ast }\right) ^{\beta _{%
\mathrm{rt}}}\left( \frac{I^{\prime }+I_{\ast }^{\prime }}{E}\right) ^{\beta
_{\mathrm{rt}}}\left\vert \mathbf{g}\right\vert ^{\beta _{\mathrm{tr}%
}}\left( \frac{m\left\vert \mathbf{g}^{\prime }\right\vert }{4E}^{2}\right)
^{\left( \beta _{\mathrm{tr}}-1\right) /2} \\
&&\times \boldsymbol{\delta }_{3}(\mathbf{G}-\mathbf{G}^{\prime })%
\boldsymbol{\delta }_{1}(\sqrt{\left\vert \mathbf{g}\right\vert ^{2}-\frac{4%
}{m}\Delta \left( I+J\right) }-\left\vert \mathbf{g}^{\prime }\right\vert )%
\mathbf{1}_{m\left\vert \mathbf{g}\right\vert ^{2}>4\Delta \left( I+J\right)
}\text{, with} \\
&&\Delta \left( I+J\right) =I^{\prime }+I_{\ast }^{\prime }+J^{\prime
}+J_{\ast }^{\prime }-I-I_{\ast }-J-J_{\ast }\text{,}
\end{eqnarray*}%
where, by Prop. $\ref{PVHSNF}$,%
\begin{equation*}
C_{\mathrm{s}}=\frac{\Gamma \left( 3/2+\delta _{\mathrm{rt}}+2e^{-\Theta _{%
\mathrm{v}}/T}+\beta _{\mathrm{tr}}/2+\beta _{\mathrm{rt}}+\beta _{\mathrm{vb%
}}\right) \Gamma \left( \delta _{\mathrm{rt}}\right) \Gamma \left(
2e^{-\Theta _{\mathrm{v}}/T}\right) }{\Gamma \left( \left( 3+\beta _{\mathrm{%
tr}}\right) /2\right) \Gamma \left( \delta _{\mathrm{rt}}+\beta _{\mathrm{rt}%
}\right) \Gamma \left( 2e^{-\Theta _{\mathrm{v}}/T}+\beta _{\mathrm{vb}%
}\right) \Gamma ^{2}\left( \delta _{\mathrm{rt}}/2\right) \Gamma ^{2}\left(
e^{-\Theta _{\mathrm{v}}/T}\right) }C\text{.}
\end{equation*}%
Moreover, by the Borgnakke-Larsen parametrization,%
\begin{equation*}
Q_{\mathrm{s}}(f,f)=\int_{\mathbb{R}^{3}\times \mathbb{R}_{+}^{2}\times %
\left[ 0,1\right] ^{4}}B_{\mathrm{s}}\left( \frac{f^{\prime }f_{\ast
}^{\prime }}{\varphi ^{\prime }\varphi _{\ast }^{\prime }}-\frac{ff_{\ast }}{%
\varphi \varphi _{\ast }}\right) \mathrm{d}\boldsymbol{\xi }_{\ast }\mathrm{d%
}I_{\ast }\mathrm{d}J_{\ast }\mathrm{d}r_{0}\mathrm{d}r_{1}\mathrm{d}R\,%
\mathrm{d}R_{1}\text{,}
\end{equation*}%
where%
\begin{eqnarray*}
B_{\mathrm{s}} &=&\frac{C_{\mathrm{s}}}{\widetilde{\Upsilon }_{\mathrm{s}}}%
E^{\zeta }\left( II_{\ast }\right) ^{\delta _{\mathrm{rt}}/2-1}\left(
JJ_{\ast }\right) ^{e^{-\Theta _{\mathrm{v}}/T}-1}\left\vert \mathbf{g}%
\right\vert ^{\beta _{\mathrm{tr}}}\left( I+I_{\ast }\right) ^{\beta _{%
\mathrm{rt}}}\left( J+J_{\ast }\right) ^{\beta _{\mathrm{vb}}} \\
&&\times e^{\left( J+J_{\ast }\right) \left( 1/T-\left( 1-e^{-\Theta _{%
\mathrm{v}}/T}\right) /\Theta _{\mathrm{v}}\right) /k_{\mathrm{B}}}\left(
r_{0}\left( 1-r_{0}\right) \right) ^{\delta _{\mathrm{rt}}/2-1}R^{\left(
\beta _{\mathrm{tr}}+1\right) /2} \\
&&\times \left( 1-R\right) ^{\delta _{\mathrm{rt}}+2e^{-\Theta _{\mathrm{v}%
}/T}+\beta _{\mathrm{rt}}+\beta _{\mathrm{vb}}-1}\left( r_{1}\left(
1-r_{1}\right) \right) ^{e^{-\Theta _{\mathrm{v}}/T}-1}R_{1}^{\delta _{%
\mathrm{rt}}+\beta _{\mathrm{rt}}-1} \\
&&\times \left( 1-R_{1}\right) ^{2e^{-\Theta _{\mathrm{v}}/T}+\beta _{%
\mathrm{vb}}-1}e^{\left( 1-R\right) \left( 1-R_{1}\right) E\left( 1/T-\left(
1-e^{-\Theta _{\mathrm{v}}/T}\right) /\Theta _{\mathrm{v}}\right) /k_{%
\mathrm{B}}}\text{ and} \\
\varphi ^{\prime }\varphi _{\ast }^{\prime } &=&E^{\delta _{\mathrm{rt}%
}+2e^{-\Theta _{\mathrm{v}}/T}-4}\left( 1-R\right) ^{\delta _{\mathrm{rt}%
}+2e^{-\Theta _{\mathrm{v}}/T}-4}\left( 1-R_{1}\right) ^{2e^{-\Theta _{%
\mathrm{v}}/T}-2}R_{1}^{\delta _{\mathrm{rt}}-2} \\
&&\!\!\!\!\!\!\!\!\!\!\!\!\!\!\!\!\!\!\!\!\!\!\!\!\!\!\!\!\!\!\times
e^{\left( 1-R\right) \left( 1-R_{1}\right) E\left( 1/T-\left( 1-e^{-\Theta _{%
\mathrm{v}}/T}\right) /\Theta _{\mathrm{v}}\right) /k_{\mathrm{B}}}\left(
r_{0}\left( 1-r_{0}\right) \right) ^{\delta _{\mathrm{rt}}/2-1}\left(
r_{1}\left( 1-r_{1}\right) \right) ^{e^{-\Theta _{\mathrm{v}}/T}-1}\text{.}
\end{eqnarray*}

\subsubsection{Fully excited state \label{SFES}}

In the fully excited state, $\delta _{\mathrm{vb}}=2$ and hence,%
\begin{equation*}
\delta =\delta _{\mathrm{rt}}+2\text{, }e=\frac{5+\delta _{\mathrm{rt}}}{2}%
\frac{k_{\mathrm{B}}}{m}T\text{, }c_{V}=\frac{5+\delta _{\mathrm{rt}}}{2}%
\frac{k_{\mathrm{B}}}{m}\text{, and }\gamma =\frac{7+\delta _{\mathrm{rt}}}{%
5+\delta _{\mathrm{rt}}}\text{.}
\end{equation*}%
The Maxwellians are of the form%
\begin{equation*}
M_{\mathrm{e}}=\dfrac{nm^{3/2}I^{\delta _{\mathrm{rt}}/2-1}}{\left( 2\pi
\right) ^{3/2}\Gamma \left( \delta _{\mathrm{rt}}/2\right) \left( k_{\mathrm{%
B}}T\right) ^{\left( 5+\delta _{\mathrm{rt}}\right) /2}}e^{-m\left\vert 
\boldsymbol{\xi }-\mathbf{u}\right\vert ^{2}/\left( 2k_{\mathrm{B}}T\right)
-\left( I+J\right) /(k_{\mathrm{B}}T)}\text{.}
\end{equation*}%
For the variable hard sphere case, the collision operator becomes%
\begin{equation*}
Q_{\mathrm{e}}(f,f)=\int_{\left( \mathbb{R}^{3}\times \mathbb{R}%
_{+}^{2}\right) ^{3}}W_{\mathrm{e}}\left( \frac{f^{\prime }f_{\ast }^{\prime
}}{\varphi ^{\prime }\varphi _{\ast }^{\prime }}-\frac{ff_{\ast }}{\varphi
\varphi _{\ast }}\right) \mathrm{d}\boldsymbol{\xi }_{\ast }\mathrm{d}%
\boldsymbol{\xi }^{\prime }\mathrm{d}\boldsymbol{\xi }_{\ast }^{\prime }%
\mathrm{d}I_{\ast }\mathrm{d}I^{\prime }\mathrm{d}I_{\ast }^{\prime }\mathrm{%
d}J_{\ast }\mathrm{d}J^{\prime }\mathrm{d}J_{\ast }^{\prime }\text{,}
\end{equation*}%
where 
\begin{equation*}
\varphi \varphi _{\ast }=\left( II_{\ast }\right) ^{\delta _{\mathrm{rt}%
}/2-1}\text{ and }\varphi ^{\prime }\varphi _{\ast }^{\prime }=\left(
I^{\prime }I_{\ast }^{\prime }\right) ^{\delta _{\mathrm{rt}}/2-1}\text{,}
\end{equation*}%
and the transition probability $\left( \ref{TPVHS}\right) $ is given by 
\begin{eqnarray*}
W_{\mathrm{e}} &=&\frac{C_{\mathrm{e}}}{4\pi }\left\vert \mathbf{g}%
\right\vert ^{\beta _{\mathrm{tr}}}\left( I+I_{\ast }\right) ^{\beta _{%
\mathrm{rt}}}\left( J+J_{\ast }\right) ^{\beta _{\mathrm{vb}}}\frac{m}{4}%
E^{\zeta -5}\left( II_{\ast }\frac{I^{\prime }}{E}\frac{I_{\ast }^{\prime }}{%
E}\right) ^{\delta _{\mathrm{rt}}/2-1} \\
&&\times \left( \frac{I^{\prime }+I_{\ast }^{\prime }}{E}\right) ^{\beta _{%
\mathrm{rt}}}\left( \frac{J^{\prime }+J_{\ast }^{\prime }}{E}\right) ^{\beta
_{\mathrm{vb}}}\left( \frac{m\left\vert \mathbf{g}^{\prime }\right\vert }{4E}%
^{2}\right) ^{\left( \beta _{\mathrm{tr}}-1\right) /2} \\
&&\times \boldsymbol{\delta }_{3}(\mathbf{G}-\mathbf{G}^{\prime })%
\boldsymbol{\delta }_{1}(\sqrt{\left\vert \mathbf{g}\right\vert ^{2}-\frac{4%
}{m}\Delta \left( I+J\right) }-\left\vert \mathbf{g}^{\prime }\right\vert )%
\mathbf{1}_{m\left\vert \mathbf{g}\right\vert ^{2}>4\Delta \left( I+J\right)
}\text{, with} \\
C_{\mathrm{e}} &=&\dfrac{\Gamma \left( 7/2+\delta _{\mathrm{rt}}+\beta _{%
\mathrm{tr}}/2+\beta _{\mathrm{rt}}+\beta _{\mathrm{vb}}\right) \Gamma
\left( \delta _{\mathrm{rt}}\right) }{\Gamma \left( \left( 3+\beta _{\mathrm{%
tr}}\right) /2\right) \Gamma \left( \delta _{\mathrm{rt}}+\beta _{\mathrm{rt}%
}\right) \Gamma \left( 2+\beta _{\mathrm{vb}}\right) \Gamma ^{2}\left(
\delta _{\mathrm{rt}}/2\right) }C\text{, and } \\
&&\Delta \left( I+J\right) =I^{\prime }+I_{\ast }^{\prime }+J^{\prime
}+J_{\ast }^{\prime }-I-I_{\ast }-J-J_{\ast }\text{.}
\end{eqnarray*}%
Moreover, by the Borgnakke-Larsen parametrization,%
\begin{equation*}
Q_{\mathrm{e}}(f,f)=\int_{\mathbb{R}^{3}\times \mathbb{R}_{+}^{2}\times %
\left[ 0,1\right] ^{4}}B_{\mathrm{e}}\left( \frac{f^{\prime }f_{\ast
}^{\prime }}{\varphi ^{\prime }\varphi _{\ast }^{\prime }}-\frac{ff_{\ast }}{%
\varphi \varphi _{\ast }}\right) \mathrm{d}\boldsymbol{\xi }_{\ast }\mathrm{d%
}I_{\ast }\mathrm{d}J_{\ast }\mathrm{d}r_{0}\mathrm{d}r_{1}\mathrm{d}R\,%
\mathrm{d}R_{1}\text{,}
\end{equation*}%
where%
\begin{eqnarray*}
B_{\mathrm{e}} &=&\widetilde{C}_{\mathrm{e}}E^{\zeta }\left( II_{\ast
}\right) ^{\delta _{\mathrm{rt}}/2-1}\left\vert \mathbf{g}\right\vert
^{\beta _{\mathrm{tr}}}\left( I+I_{\ast }\right) ^{\beta _{\mathrm{rt}%
}}\left( J+J_{\ast }\right) ^{\beta _{\mathrm{vb}}}\left( r_{0}\left(
1-r_{0}\right) \right) ^{\delta _{\mathrm{rt}}/2-1} \\
&&\times R^{\left( \beta _{\mathrm{tr}}+1\right) /2}\left( 1-R\right)
^{\delta _{\mathrm{rt}}+\beta _{\mathrm{rt}}+\beta _{\mathrm{vb}%
}+1}R_{1}^{\delta _{\mathrm{rt}}+\beta _{\mathrm{rt}}-1}\left(
1-R_{1}\right) ^{\beta _{\mathrm{vb}}+1}\text{ and} \\
\varphi ^{\prime }\varphi _{\ast }^{\prime } &=&E^{\delta _{\mathrm{rt}%
}-2}\left( 1-R\right) ^{\delta _{\mathrm{rt}}-2}R_{1}^{\delta _{\mathrm{rt}%
}-2}\left( r_{0}\left( 1-r_{0}\right) \right) ^{\delta _{\mathrm{rt}}/2-1}%
\text{.}
\end{eqnarray*}

\subsection{Vibrationally resonant collisions\label{SVRC}}

This section concerns the particular case considered above, assuming
additionally that the collisions are vibrationally resonant. In a
vibrationally resonant collision, there is an exchange of energy between the
kinetic mode and the rotational internal energy mode, while the total
vibrational internal energy is conserved. That is, also the vibrational part
of the internal energy is conserved during a collision. The conservation of
total energy is split into conservation of vibrational energy and kinetic
and rotational energy in total%
\begin{eqnarray*}
J+J_{\ast } &=&J^{\prime }+J_{\ast }^{\prime }\text{ and} \\
\frac{m}{2}\left\vert \boldsymbol{\xi }\right\vert ^{2}+\frac{m}{2}%
\left\vert \boldsymbol{\xi }_{\ast }\right\vert ^{2}+I+I_{\ast } &=&\frac{m}{%
2}\left\vert \boldsymbol{\xi }^{\prime }\right\vert ^{2}+\frac{m}{2}%
\left\vert \boldsymbol{\xi }_{\ast }^{\prime }\right\vert ^{2}+I^{\prime
}+I_{\ast }^{\prime }
\end{eqnarray*}%
or%
\begin{eqnarray*}
\Delta J:=J^{\prime }+J_{\ast }^{\prime }-J-J_{\ast } &=&0\text{ and} \\
E_{\mathrm{vr}}:=\frac{m}{4}\left\vert \mathbf{g}\right\vert ^{2}+I+I_{\ast
} &=&\frac{m}{4}\left\vert \mathbf{g}^{\prime }\right\vert ^{2}+I^{\prime
}+I_{\ast }^{\prime }=:E_{\mathrm{vr}}^{\prime }\text{.}
\end{eqnarray*}

In the variable hard sphere like case the transition probability will be of
the form%
\begin{equation*}
W_{\mathrm{vr}}=W_{\mathrm{s}}\boldsymbol{\delta }_{1}\!\left( \Delta
J\right) \text{,}
\end{equation*}%
where the normalization factor becomes, see Appendix \ref{AC},%
\begin{eqnarray*}
\Upsilon _{\mathrm{vr}} &=&\frac{C}{C_{\mathrm{vr}}}\frac{\pi 4^{\left(
\beta _{\mathrm{tr}}+1\right) /2}}{m^{\left( \beta _{\mathrm{tr}}+3\right)
/2+1}}E^{\zeta }E_{\mathrm{vr}}^{\delta _{\mathrm{rt}}+\beta _{\mathrm{rt}%
}+\left( \beta _{\mathrm{tr}}+1\right) /2}\left( J+J_{\ast }\right)
^{2e^{-\Theta _{\mathrm{v}}/T_{\mathrm{vb}}}+\beta _{\mathrm{vb}}-1}\text{,
with} \\
C_{\mathrm{vr}} &=&\frac{\Gamma \left( \delta _{\mathrm{rt}}+\beta _{\mathrm{%
rt}}+\left( 3+\beta _{\mathrm{tr}}\right) /2\right) \Gamma \left( \delta _{%
\mathrm{rt}}\right) \Gamma \left( 2e^{-\Theta _{\mathrm{v}}/T_{\mathrm{vb}%
}}\right) }{\Gamma \left( \left( 3+\beta _{\mathrm{tr}}\right) /2\right)
\Gamma \left( \delta _{\mathrm{rt}}+\beta _{\mathrm{rt}}\right) \Gamma
^{2}\left( \delta _{\mathrm{rt}}/2\right) \Gamma ^{2}\left( e^{-\Theta _{%
\mathrm{v}}/T_{\mathrm{vb}}}\right) }C\text{.}
\end{eqnarray*}%
The vector space of collision invariants is generated by 
\begin{equation*}
\left\{ 1,\xi _{x},\xi _{y},\xi _{z},m\left\vert \boldsymbol{\xi }%
\right\vert ^{2}+2I,J\right\} \text{.}
\end{equation*}%
and the Maxwellians are of the form%
\begin{eqnarray*}
M_{\mathrm{vr}} &=&M_{\mathrm{tr}}M_{\mathrm{rt}}M_{\mathrm{vb}}\text{,
where }M_{\mathrm{tr}}=\dfrac{nm^{3/2}}{\left( 2\pi k_{\mathrm{B}}T_{\mathrm{%
tr/rt}}\right) ^{3/2}}e^{-m\left\vert \boldsymbol{\xi }-\mathbf{u}%
\right\vert ^{2}/\left( 2k_{\mathrm{B}}T_{\mathrm{tr/rt}}\right) }\text{,} \\
&&M_{\mathrm{vb}}=\dfrac{\left( 1-e^{-\Theta _{\mathrm{v}}/T_{\mathrm{vb}%
}}\right) ^{e^{-\Theta _{\mathrm{v}}/T_{\mathrm{vb}}}}J^{e^{-\Theta _{%
\mathrm{v}}/T_{\mathrm{vb}}}-1}}{\Gamma \left( e^{-\Theta _{\mathrm{v}}/T_{%
\mathrm{vb}}}\right) (\Theta _{\mathrm{v}}k_{\mathrm{B}})^{e^{-\Theta _{%
\mathrm{v}}/T_{\mathrm{vb}}}}}e^{-\left( 1-e^{-\Theta _{\mathrm{v}}/T_{%
\mathrm{vb}}}\right) J/(\Theta _{\mathrm{v}}k_{\mathrm{B}})}\text{,} \\
&&\text{ }M_{\mathrm{rt}}=\dfrac{I^{\delta _{\mathrm{rt}}/2-1}}{\Gamma
\left( \delta _{\mathrm{rt}}/2\right) (k_{\mathrm{B}}T_{\mathrm{tr/rt}%
})^{\delta _{\mathrm{rt}}/2}}e^{-I/(k_{\mathrm{B}}T_{\mathrm{tr/rt}})}\text{%
, }T_{\mathrm{tr/rt}}=\dfrac{3T_{\mathrm{tr}}+\delta _{\mathrm{rt}}T_{%
\mathrm{rt}}}{3+\delta _{\mathrm{rt}}}\text{,} \\
&&T_{\mathrm{tr}}=\frac{2}{3nk_{\mathrm{B}}}(M_{\mathrm{vr}},\dfrac{m}{2}%
\left\vert \boldsymbol{\xi }-\mathbf{u}\right\vert ^{2})\text{, }T_{\mathrm{%
rt}}=\frac{2}{\delta _{\mathrm{rt}}nk_{\mathrm{B}}}(M_{\mathrm{vr}},I)\text{%
, and} \\
\text{ } &&T_{\mathrm{vb}}=\frac{2}{\delta _{\mathrm{vb}}nk_{\mathrm{B}}}(M_{%
\mathrm{vr}},J)\text{, with }\delta _{\mathrm{vb}}=\dfrac{2\Theta _{\mathrm{v%
}}}{T_{\mathrm{vb}}\left( e^{\Theta _{\mathrm{v}}/T_{\mathrm{vb}}}-1\right) }%
\text{.}
\end{eqnarray*}%
The number of internal degrees of freedom, the specific heat at constant
volume, and the ratio of specific heats are given by the expressions $\left( %
\ref{DOF}\right) ,\left( \ref{SHCV}\right) ,\left( \ref{RSH}\right) $, where 
$T$ is replaced by $T_{\mathrm{vb}}$, and the weight factor $\varphi _{%
\mathrm{vb}}$ becomes%
\begin{equation*}
\varphi _{\mathrm{vb}}=J^{e^{-\Theta _{\mathrm{v}}/T_{\mathrm{vb}%
}}-1}e^{J\left( 1/T_{\mathrm{vb}}-\left( 1-e^{-\Theta _{\mathrm{v}}/T_{%
\mathrm{vb}}}\right) /\Theta _{\mathrm{v}}\right) /k_{\mathrm{B}}}\text{,}
\end{equation*}%
while the specific internal energy is given by%
\begin{equation*}
e=\left( \frac{3+\delta _{\mathrm{rt}}}{2}T_{\mathrm{tr/rt}}+\dfrac{\Theta _{%
\mathrm{v}}}{e^{\Theta _{\mathrm{v}}/T_{\mathrm{vb}}}-1}\right) \frac{k_{%
\mathrm{B}}}{m}\text{.}
\end{equation*}%
Furthermore, the collision operator becomes%
\begin{equation*}
Q_{\mathrm{vr}}(f,f)=\int_{\left( \mathbb{R}^{3}\times \mathbb{R}%
_{+}^{2}\right) ^{3}}W_{\mathrm{vr}}\left( \frac{f^{\prime }f_{\ast
}^{\prime }}{\varphi ^{\prime }\varphi _{\ast }^{\prime }}-\frac{ff_{\ast }}{%
\varphi \varphi _{\ast }}\right) \mathrm{d}\boldsymbol{\xi }_{\ast }\mathrm{d%
}\boldsymbol{\xi }^{\prime }\mathrm{d}\boldsymbol{\xi }_{\ast }^{\prime }%
\mathrm{d}I_{\ast }\mathrm{d}I^{\prime }\mathrm{d}I_{\ast }^{\prime }\mathrm{%
d}J_{\ast }\mathrm{d}J^{\prime }\mathrm{d}J_{\ast }^{\prime }\text{,}
\end{equation*}%
where 
\begin{eqnarray*}
\varphi \varphi _{\ast } &=&\left( II_{\ast }\right) ^{\delta _{\mathrm{rt}%
}/2-1}\left( JJ_{\ast }\right) ^{e^{-\Theta _{\mathrm{v}}/T_{\mathrm{vb}%
}}-1}e^{\left( J+J_{\ast }\right) \left( 1/T_{\mathrm{vb}}-\left(
1-e^{-\Theta _{\mathrm{v}}/T_{\mathrm{vb}}}\right) /\Theta _{\mathrm{v}%
}\right) /k_{\mathrm{B}}}\text{ and } \\
\varphi ^{\prime }\varphi _{\ast }^{\prime } &=&\left( I^{\prime }I_{\ast
}^{\prime }\right) ^{\delta _{\mathrm{rt}}/2-1}\left( J^{\prime }J_{\ast
}^{\prime }\right) ^{e^{-\Theta _{\mathrm{v}}/T_{\mathrm{vb}}}-1}e^{\left(
J^{\prime }+J_{\ast }^{\prime }\right) \left( 1/T_{\mathrm{vb}}-\left(
1-e^{-\Theta _{\mathrm{v}}/T_{\mathrm{vb}}}\right) /\Theta _{\mathrm{v}%
}\right) /k_{\mathrm{B}}}\text{,}
\end{eqnarray*}%
and the transition probability is given by%
\begin{eqnarray*}
W_{\mathrm{vr}}= &&\frac{C_{\mathrm{vr}}}{4\pi }\left\vert \mathbf{g}%
\right\vert ^{\beta _{\mathrm{tr}}}\left( I+I_{\ast }\right) ^{\beta _{%
\mathrm{rt}}}\left( J+J_{\ast }\right) ^{\beta _{\mathrm{vb}}-1}\frac{m}{4}%
\frac{E^{\zeta }}{E_{\mathrm{vr}}^{3}}\left( \frac{m\left\vert \mathbf{g}%
^{\prime }\right\vert }{4E_{\mathrm{vr}}}^{2}\right) ^{\left( \beta _{%
\mathrm{tr}}-1\right) /2} \\
\times &&\left( \frac{I^{\prime }+I_{\ast }^{\prime }}{E_{\mathrm{vr}}}%
\right) ^{\beta _{\mathrm{rt}}}\left( II_{\ast }\frac{I^{\prime }}{E_{%
\mathrm{vr}}}\frac{I_{\ast }^{\prime }}{E_{\mathrm{vr}}}\right) ^{\delta _{%
\mathrm{rt}}/2-1}\left( JJ_{\ast }\frac{J^{\prime }}{J^{\prime }+J_{\ast
}^{\prime }}\frac{J_{\ast }^{\prime }}{J^{\prime }+J_{\ast }^{\prime }}%
\right) ^{e^{-\Theta _{\mathrm{v}}/T_{\mathrm{vb}}}-1} \\
\times &&\boldsymbol{\delta }_{3}(\mathbf{G}-\mathbf{G}^{\prime })%
\boldsymbol{\delta }_{1}(\sqrt{\left\vert \mathbf{g}\right\vert ^{2}-\frac{4%
}{m}\Delta I}-\left\vert \mathbf{g}^{\prime }\right\vert )\boldsymbol{\delta 
}_{1}(\Delta J)\!\mathbf{1}_{m\left\vert \mathbf{g}\right\vert ^{2}>4\Delta
I}\text{,\ with} \\
&&\Delta I:=I^{\prime }+I_{\ast }^{\prime }-I-I_{\ast }\text{ and }\Delta
J=J^{\prime }+J_{\ast }^{\prime }-J-J_{\ast }\text{.}
\end{eqnarray*}%
Moreover, by a Borgnakke-Larsen parametrization, noting first that%
\begin{eqnarray*}
\mathrm{d}\boldsymbol{\xi }^{\prime }\mathrm{d}\boldsymbol{\xi }_{\ast
}^{\prime } &=&\frac{4E_{\mathrm{vr}}}{m}R\mathrm{d}\mathbf{G}^{\prime }%
\mathrm{d}\boldsymbol{\sigma \,}\,\mathrm{d\!}\left\vert \mathbf{g}^{\prime
}\right\vert \text{, }\mathrm{d}I^{\prime }\mathrm{d}I_{\ast }^{\prime }=E_{%
\mathrm{vr}}^{2}(1-R)\mathrm{d}r_{0}\mathrm{d}R\text{, and} \\
\mathrm{d}J^{\prime }\mathrm{d}J_{\ast }^{\prime } &=&\left( J^{\prime
}+J_{\ast }^{\prime }\right) \mathrm{d}r_{1}\mathrm{d}(J^{\prime }+J_{\ast
}^{\prime })\text{, with }R=m\left\vert \mathbf{g}^{\prime }\right\vert
^{2}/(4E_{\mathrm{vr}})\text{,}
\end{eqnarray*}%
the collision operator will be of the form%
\begin{equation*}
Q_{\mathrm{vr}}(f,f)=\int_{\mathbb{R}^{3}\times \mathbb{R}_{+}^{2}\times %
\left[ 0,1\right] ^{3}}B_{\mathrm{vr}}\left( \frac{f^{\prime }f_{\ast
}^{\prime }}{\varphi ^{\prime }\varphi _{\ast }^{\prime }}-\frac{ff_{\ast }}{%
\varphi \varphi _{\ast }}\right) \mathrm{d}\boldsymbol{\xi }_{\ast }\mathrm{d%
}I_{\ast }\mathrm{d}J_{\ast }\mathrm{d}r_{0}\mathrm{d}r_{1}\mathrm{d}R\text{,%
}
\end{equation*}%
where%
\begin{eqnarray*}
B_{\mathrm{vr}} &=&C_{\mathrm{vr}}E^{\zeta }\left( II_{\ast }\right)
^{\delta _{\mathrm{rt}}/2-1}\left( JJ_{\ast }\right) ^{e^{-\Theta _{\mathrm{v%
}}/T_{\mathrm{vb}}}-1}\left\vert \mathbf{g}\right\vert ^{\beta _{\mathrm{tr}%
}}\left( I+I_{\ast }\right) ^{\beta _{\mathrm{rt}}}\left( J+J_{\ast }\right)
^{\beta _{\mathrm{vb}}} \\
&&\times e^{\left( J+J_{\ast }\right) \left( 1/T_{\mathrm{vb}}-\left(
1-e^{-\Theta _{\mathrm{v}}/T_{\mathrm{vb}}}\right) /\Theta _{\mathrm{v}%
}\right) /k_{\mathrm{B}}}\left( r_{0}\left( 1-r_{0}\right) \right) ^{\delta
_{\mathrm{rt}}/2-1} \\
&&\times \left( r_{1}\left( 1-r_{1}\right) \right) ^{e^{-\Theta _{\mathrm{v}%
}/T_{\mathrm{vb}}}-1}R^{\left( \beta _{\mathrm{tr}}+1\right) /2}\left(
1-R\right) ^{\delta _{\mathrm{rt}}+\beta _{\mathrm{rt}}-1}\text{,} \\
\varphi ^{\prime }\varphi _{\ast }^{\prime } &=&E_{\mathrm{vr}}^{\delta _{%
\mathrm{rt}}-2}\left( J+J_{\ast }\right) ^{2e^{-\Theta _{\mathrm{v}}/T_{%
\mathrm{vb}}}-2}e^{\left( J+J_{\ast }\right) \left( 1/T_{\mathrm{vb}}-\left(
1-e^{-\Theta _{\mathrm{v}}/T_{\mathrm{vb}}}\right) /\Theta _{\mathrm{v}%
}\right) /k_{\mathrm{B}}} \\
&&\times \left( r_{0}\left( 1-r_{0}\right) \right) ^{\delta _{\mathrm{rt}%
}/2-1}\left( r_{1}\left( 1-r_{1}\right) \right) ^{e^{-\Theta _{\mathrm{v}%
}/T_{\mathrm{vb}}}-1}\left( 1-R\right) ^{\delta _{\mathrm{rt}}-2}\text{.}
\end{eqnarray*}

\subsection{Rotationally and vibrationally resonant collisions\label{SRVRC}}

This section concerns the particular case considered above, assuming that
the collisions are fully---that is, both rotationally and
vibrationally---resonant. In a fully resonant collision, there is no
exchange of energy between the kinetic mode and either of the (rotational or
vibrational) internal energy modes, or between the two internal energy
modes. That is, both the rotational part and the vibrational part of the
internal energy are conserved during a collision. The conservation of total
energy is split into%
\begin{equation*}
I+I_{\ast }=I^{\prime }+I_{\ast }^{\prime }\text{, }J+J_{\ast }=J^{\prime
}+J_{\ast }^{\prime }\text{, and }\left\vert \boldsymbol{\xi }\right\vert
^{2}+\left\vert \boldsymbol{\xi }_{\ast }\right\vert ^{2}=\left\vert 
\boldsymbol{\xi }^{\prime }\right\vert ^{2}+\left\vert \boldsymbol{\xi }%
_{\ast }^{\prime }\right\vert ^{2}
\end{equation*}%
or%
\begin{equation*}
\Delta I=0\text{, }\Delta J=0\text{, and }\left\vert \mathbf{g}\right\vert
=\left\vert \mathbf{g}^{\prime }\right\vert \text{.}
\end{equation*}

In the variable hard sphere like case the transition probability will be of
the form%
\begin{equation*}
W_{\mathrm{r}}=W_{\mathrm{vr}}\boldsymbol{\delta }_{1}\!\left( \Delta
I\right) =W_{\mathrm{s}}\boldsymbol{\delta }_{1}\!\left( \Delta I\right) 
\boldsymbol{\delta }_{1}\!\left( \Delta J\right) \text{,}
\end{equation*}%
where the normalization factor becomes%
\begin{eqnarray*}
\Upsilon _{\mathrm{r}} &=&\frac{C}{C_{\mathrm{r}}}\frac{\pi }{m}E^{\zeta
}\left\vert \mathbf{g}\right\vert ^{\beta _{\mathrm{tr}}+1}\left( I+I_{\ast
}\right) ^{\delta _{\mathrm{rt}}+\beta _{\mathrm{rt}}-1}\left( J+J_{\ast
}\right) ^{2e^{-\Theta _{\mathrm{v}}/T_{\mathrm{vb}}}+\beta _{\mathrm{vb}}-1}%
\text{, with} \\
C_{\mathrm{r}} &=&\frac{\Gamma \left( \delta _{\mathrm{rt}}\right) \Gamma
\left( 2e^{-\Theta _{\mathrm{v}}/T_{\mathrm{vb}}}\right) }{\Gamma ^{2}\left(
\delta _{\mathrm{rt}}/2\right) \Gamma ^{2}\left( e^{-\Theta _{\mathrm{v}}/T_{%
\mathrm{vb}}}\right) }C\text{.}
\end{eqnarray*}%
The vector space of collision invariants is generated by 
\begin{equation*}
\left\{ 1,\xi _{x},\xi _{y},\xi _{z},\left\vert \boldsymbol{\xi }\right\vert
^{2},I,J\right\} \text{.}
\end{equation*}%
and the Maxwellians become of the form%
\begin{eqnarray*}
M_{\mathrm{r}} &=&M_{\mathrm{tr}}M_{\mathrm{rt}}M_{\mathrm{vb}}\text{, with }%
M_{\mathrm{tr}}=\dfrac{nm^{3/2}}{\left( 2\pi k_{\mathrm{B}}T_{\mathrm{tr}%
}\right) ^{3/2}}e^{-m\left\vert \boldsymbol{\xi }-\mathbf{u}\right\vert
^{2}/\left( 2k_{\mathrm{B}}T_{\mathrm{tr}}\right) }\text{,} \\
&&M_{\mathrm{rt}}=\dfrac{I^{\delta _{\mathrm{rt}}/2-1}}{\Gamma \left( \delta
_{\mathrm{rt}}/2\right) (k_{\mathrm{B}}T_{\mathrm{rt}})^{\delta _{\mathrm{rt}%
}/2}}e^{-I/(k_{\mathrm{B}}T_{\mathrm{rt}})}\text{, and } \\
&&M_{\mathrm{vb}}=\dfrac{\left( 1-e^{-\Theta _{\mathrm{v}}/T_{\mathrm{vb}%
}}\right) ^{e^{-\Theta _{\mathrm{v}}/T_{\mathrm{vb}}}}J^{e^{-\Theta _{%
\mathrm{v}}/T_{\mathrm{vb}}}-1}}{\Gamma \left( e^{-\Theta _{\mathrm{v}}/T_{%
\mathrm{vb}}}\right) (\Theta _{\mathrm{v}}k_{\mathrm{B}})^{e^{-\Theta _{%
\mathrm{v}}/T_{\mathrm{vb}}}}}e^{-\left( 1-e^{-\Theta _{\mathrm{v}}/T_{%
\mathrm{vb}}}\right) J/(\Theta _{\mathrm{v}}k_{\mathrm{B}})}\text{, } \\
&&\text{where }T_{\mathrm{tr}}=\frac{2}{3nk_{\mathrm{B}}}(M_{\mathrm{r}},%
\dfrac{m}{2}\left\vert \boldsymbol{\xi }-\mathbf{u}\right\vert ^{2})\text{, }%
T_{\mathrm{rt}}=\frac{2}{\delta _{\mathrm{rt}}nk_{\mathrm{B}}}(M_{\mathrm{r}%
},I)\text{, and } \\
&&T_{\mathrm{vb}}=\frac{2}{\delta _{\mathrm{vb}}nk_{\mathrm{B}}}(M_{\mathrm{r%
}},J)\text{, with }\delta _{\mathrm{vb}}=\dfrac{2\Theta _{\mathrm{v}}}{T_{%
\mathrm{vb}}\left( e^{\Theta _{\mathrm{v}}/T_{\mathrm{vb}}}-1\right) }\text{.%
}
\end{eqnarray*}%
Furthermore, the collision operator becomes%
\begin{equation*}
Q_{\mathrm{r}}(f,f)=\int_{\left( \mathbb{R}^{3}\times \mathbb{R}%
_{+}^{2}\right) ^{3}}W_{\mathrm{r}}\left( \frac{f^{\prime }f_{\ast }^{\prime
}}{\varphi ^{\prime }\varphi _{\ast }^{\prime }}-\frac{ff_{\ast }}{\varphi
\varphi _{\ast }}\right) \mathrm{d}\boldsymbol{\xi }_{\ast }\mathrm{d}%
\boldsymbol{\xi }^{\prime }\mathrm{d}\boldsymbol{\xi }_{\ast }^{\prime }%
\mathrm{d}I_{\ast }\mathrm{d}I^{\prime }\mathrm{d}I_{\ast }^{\prime }\mathrm{%
d}J_{\ast }\mathrm{d}J^{\prime }\mathrm{d}J_{\ast }^{\prime }\text{,}
\end{equation*}%
where the transition probability is given by%
\begin{multline*}
W_{\mathrm{r}}=\frac{C_{\mathrm{r}}}{4\pi }E^{\zeta }\left\vert \mathbf{g}%
\right\vert ^{\beta _{\mathrm{tr}}-2}\left( I+I_{\ast }\right) ^{\beta _{%
\mathrm{rt}}-1}\left( J+J_{\ast }\right) ^{\beta _{\mathrm{vb}}-1}\left(
II_{\ast }\frac{I^{\prime }}{I+I_{\ast }}\frac{I_{\ast }^{\prime }}{%
I+I_{\ast }}\right) ^{\delta _{\mathrm{rt}}/2-1} \\
\times \left( JJ_{\ast }\frac{J^{\prime }}{J+J_{\ast }}\frac{J_{\ast
}^{\prime }}{J+J_{\ast }}\right) ^{e^{-\Theta _{\mathrm{v}}/T_{\mathrm{vb}%
}}-1}\boldsymbol{\delta }_{3}(\mathbf{G}-\mathbf{G}^{\prime })\boldsymbol{%
\delta }_{1}(\left\vert \mathbf{g}\right\vert -\left\vert \mathbf{g}^{\prime
}\right\vert )\boldsymbol{\delta }_{1}(\Delta I)\boldsymbol{\delta }%
_{1}(\Delta J)\text{.}
\end{multline*}%
Moreover, by a Borgnakke-Larsen parametrization, 
\begin{equation*}
Q_{\mathrm{r}}(f,f)=\int_{\mathbb{R}^{3}\times \mathbb{R}_{+}^{2}\times %
\left[ 0,1\right] ^{2}}B_{\mathrm{r}}\left( \frac{f^{\prime }f_{\ast
}^{\prime }}{\varphi ^{\prime }\varphi _{\ast }^{\prime }}-\frac{ff_{\ast }}{%
\varphi \varphi _{\ast }}\right) \mathrm{d}\boldsymbol{\xi }_{\ast }\mathrm{d%
}I_{\ast }\mathrm{d}J_{\ast }\mathrm{d}r_{0}\mathrm{d}r_{1}\text{,}
\end{equation*}%
where%
\begin{eqnarray*}
B_{\mathrm{r}} &=&C_{\mathrm{r}}E^{\zeta }\left\vert \mathbf{g}\right\vert
^{\beta _{\mathrm{tr}}}\left( II_{\ast }r_{0}\left( 1-r_{0}\right) \right)
^{\delta _{\mathrm{rt}}/2-1}\left( I+I_{\ast }\right) ^{\beta _{\mathrm{rt}}}
\\
&&\times \left( J+J_{\ast }\right) ^{\beta _{\mathrm{vb}}}\left( JJ_{\ast
}r_{1}\left( 1-r_{1}\right) \right) ^{e^{-\Theta _{\mathrm{v}}/T_{\mathrm{vb}%
}}-1}\text{ and} \\
\varphi ^{\prime }\varphi _{\ast }^{\prime } &=&\left( I+I_{\ast }\right)
^{\delta _{\mathrm{rt}}-2}\left( r_{0}\left( 1-r_{0}\right) \right) ^{\delta
_{\mathrm{rt}}/2-1}\left( r_{1}\left( 1-r_{1}\right) \right) ^{e^{-\Theta _{%
\mathrm{v}}/T_{\mathrm{vb}}}-1} \\
&&\times \left( J+J_{\ast }\right) ^{2e^{-\Theta _{\mathrm{v}}/T_{\mathrm{vb}%
}}-2}e^{\left( J+J_{\ast }\right) \left( 1/T_{\mathrm{vb}}-\left(
1-e^{-\Theta _{\mathrm{v}}/T_{\mathrm{vb}}}\right) /\Theta _{\mathrm{v}%
}\right) /k_{\mathrm{B}}}\text{.}
\end{eqnarray*}

\begin{appendices}
\section{Proof of Proposition \protect\ref{PDVRQF} \label{AA}}

In this appendix, we present the proof of Prop. \ref{PDVRQF}.

\begin{proof}
(Prop. \ref{PDVRQF}) Denoting by 
\begin{eqnarray*}
\phi _{1} &=&M^{1/2}\text{, }\phi _{2}=M^{1/2}\xi _{x}\text{, }\phi
_{3}=M^{1/2}\xi _{y}\text{, }\phi _{4}=M^{1/2}\xi _{z}\text{, and } \\
\phi _{5} &=&\frac{M^{1/2}}{m}\left( \frac{m}{2}\left\vert \boldsymbol{\xi }%
\right\vert ^{2}+\left\Vert \mathbf{J}\right\Vert _{1}\right) =\frac{M^{1/2}%
}{m}\left( \frac{m}{2}\left\vert \boldsymbol{\xi }\right\vert
^{2}+J_{0}+...+J_{N}\right) \text{,}
\end{eqnarray*}%
for a Maxwellian $M=\dfrac{nm^{3/2}\varphi }{\left( 2\pi \right)
^{3/2}\left( k_{\mathrm{B}}T\right) ^{\left( 5+2N\right) /2}}e^{-m\left\vert 
\boldsymbol{\xi }\right\vert ^{2}/\left( 2k_{\mathrm{B}}T\right) -\left\Vert 
\mathbf{J}\right\Vert _{1}/\left( k_{\mathrm{B}}T\right) }$ at rest,
introduce the matrix%
\begin{eqnarray*}
&&A=\left( \left( \phi _{i},\left( \xi _{x}+u\right) \phi _{j}\right)
\right) _{i,j=1}^{5} \\
&=&\left( 
\begin{array}{ccccc}
u\left( 1,M\right) & \left( \xi _{x}^{2},M\right) & 0 & 0 & u\left( \phi
_{5},M^{1/2}\right) \\ 
\left( \xi _{x}^{2},M\right) & u\left( \xi _{x}^{2},M\right) & 0 & 0 & 
\left( \phi _{5},\xi _{x}^{2}M^{1/2}\right) \\ 
0 & 0 & u\left( \xi _{y}^{2},M\right) & 0 & 0 \\ 
0 & 0 & 0 & u\left( \xi _{z}^{2},M\right) & 0 \\ 
u\left( \phi _{5},M^{1/2}\right) & \left( \phi _{5},\xi
_{x}^{2}M^{1/2}\right) & 0 & 0 & u(\phi _{5},\phi _{5})%
\end{array}%
\right) \text{.}
\end{eqnarray*}%
Noting that%
\begin{eqnarray*}
\left( 1,M\right) &=&n\text{, }\left( \xi _{x}^{2},M\right) =\left( \xi
_{y}^{2},M\right) =\left( \xi _{z}^{2},M\right) =\dfrac{k_{\mathrm{B}}}{m}%
T\left( 1,M\right) =n\dfrac{k_{\mathrm{B}}}{m}T\text{,} \\
\left( \phi _{5},M^{1/2}\right) &=&ne\text{, }\left( \phi _{5},\xi
_{x}^{2}M^{1/2}\right) =\dfrac{k_{\mathrm{B}}}{m}T\left( \left( \phi
_{5},M^{1/2}\right) +\dfrac{k_{\mathrm{B}}}{m}T\left( 1,M\right) \right) \\
&=&n\dfrac{k_{\mathrm{B}}}{m}T\left( e+\dfrac{k_{\mathrm{B}}}{m}T\right) 
\text{, with }e=\frac{3}{2}\dfrac{k_{\mathrm{B}}}{m}T+\frac{1}{m}\left\Vert 
\boldsymbol{\theta }\right\Vert _{1}\text{,}
\end{eqnarray*}%
and denoting 
\begin{equation*}
\Omega =\dfrac{m}{n}(\phi _{5},\phi _{5})=\dfrac{1}{\rho }\int_{\mathbb{R}%
^{3}\times \mathbb{R}_{+}^{N+1}}\left( \frac{m}{2}\left\vert \boldsymbol{\xi 
}\right\vert ^{2}+\left\Vert \mathbf{J}\right\Vert _{1}\right) ^{2}M\,%
\mathrm{d}\boldsymbol{\xi \,}\mathrm{d}\mathbf{J}\text{,}
\end{equation*}%
we obtain that%
\begin{eqnarray*}
&&\frac{m^{3}}{n^{5}k_{\mathrm{B}}^{3}T^{3}}\det A \\
&=&\frac{mu^{2}}{k_{\mathrm{B}}T}\left\vert 
\begin{array}{ccc}
u & \dfrac{k_{\mathrm{B}}}{m}T & ue \\ 
\dfrac{k_{\mathrm{B}}}{m}T & u\dfrac{k_{\mathrm{B}}}{m}T & \dfrac{k_{\mathrm{%
B}}}{m}T\left( e+\dfrac{k_{\mathrm{B}}}{m}T\right) \\ 
ue & \dfrac{k_{\mathrm{B}}}{m}T\left( e+\dfrac{k_{\mathrm{B}}}{m}T\right) & u%
\dfrac{\Omega }{m}%
\end{array}%
\right\vert \\
&=&u\left\vert 
\begin{array}{ccc}
u & \dfrac{k_{\mathrm{B}}}{m}T & ue \\ 
u & u^{2} & u\left( e+\dfrac{k_{\mathrm{B}}}{m}T\right) \\ 
0 & \dfrac{k_{\mathrm{B}}^{2}}{m^{2}}T^{2} & u\left( \dfrac{\Omega }{m}%
-e^{2}\right)%
\end{array}%
\right\vert =u^{3}\left\vert 
\begin{array}{ccc}
1 & 0 & e \\ 
0 & u^{2}-\dfrac{k_{\mathrm{B}}}{m}T & \dfrac{k_{\mathrm{B}}}{m}T \\ 
0 & \dfrac{k_{\mathrm{B}}^{2}}{m^{2}}T^{2} & \dfrac{\Omega }{m}-e^{2}%
\end{array}%
\right\vert \\
&=&u^{3}\left( \left( u^{2}-\dfrac{k_{\mathrm{B}}}{m}T\right) \left( \dfrac{%
\Omega }{m}-e^{2}\right) -\dfrac{k_{\mathrm{B}}^{3}}{m^{3}}T^{3}\right) 
\text{.}
\end{eqnarray*}%
Hence,%
\begin{equation*}
\det A=0\Leftrightarrow u=0\vee u=\pm \sqrt{\widetilde{\gamma }\dfrac{k_{%
\mathrm{B}}}{m}T}\text{, }
\end{equation*}%
where $\widetilde{\gamma }=\left( 2+\widetilde{S}\right) /\widetilde{S}$,
with $\widetilde{S}=2m^{2}\left( \Omega /m-e^{2}\right) /\left( k_{\mathrm{B}%
}T\right) ^{2}$.
\end{proof}

\section{Proof of Proposition \protect\ref{PDIE} \label{AB}}

In this appendix, we present the proof of Prop. \ref{PDIE}.

\begin{proof}
(Prop. \ref{PDIE}) We first rewrite%
\begin{equation*}
I_{j}=\alpha k_{\mathrm{B}}T\left( j-1\right) \text{, where }\alpha =\frac{%
\Theta _{\mathrm{v}i}}{T}>0\text{.}
\end{equation*}%
Then we can derive that%
\begin{equation*}
Z_{0i}=\sum_{k=0}^{N_{i}-1}e^{-\alpha k}=\frac{1-e^{-\alpha N_{i}}}{%
1-e^{-\alpha }}=\frac{e^{\alpha }}{e^{\alpha }-1}\frac{e^{\alpha N_{i}}-1}{%
e^{\alpha N_{i}}}\rightarrow \frac{e^{\alpha }}{e^{\alpha }-1}\text{ as }%
N_{i}\rightarrow \infty
\end{equation*}%
and%
\begin{equation*}
Z_{1i}=\alpha k_{\mathrm{B}}T\sum_{k=1}^{N_{i}-1}ke^{-\alpha k}\rightarrow
\alpha k_{\mathrm{B}}T\frac{e^{\alpha }}{\left( e^{\alpha }-1\right) ^{2}}%
\text{ as }N_{i}\rightarrow \infty \text{,}
\end{equation*}%
where%
\begin{eqnarray*}
\sum_{k=1}^{N_{i}-1}ke^{-\alpha k}
&=&\sum\limits_{j=1}^{N_{i}-1}\sum\limits_{k=j}^{N_{i}-1}e^{-\alpha
k}=\sum\limits_{j=1}^{N_{i}-1}\frac{e^{-\alpha j}-e^{-\alpha N_{i}}}{%
1-e^{-\alpha }} \\
&=&\frac{e^{-\alpha }}{1-e^{-\alpha }}\left( \frac{1-e^{\alpha \left(
1-N_{i}\right) }}{1-e^{-\alpha }}-\left( N_{i}-1\right) e^{\alpha \left(
1-N_{i}\right) }\right) \\
&=&\frac{e^{\alpha }}{\left( e^{\alpha }-1\right) ^{2}}\left( \frac{%
e^{\alpha N_{i}}-1}{e^{\alpha N_{i}}}-N_{i}\frac{e^{\alpha }-1}{e^{\alpha
N_{i}}}\right) \\
&=&Z_{0i}\left( \frac{1}{e^{\alpha }-1}-\frac{N_{i}}{e^{\alpha N_{i}}-1}%
\right) \text{.}
\end{eqnarray*}%
Then%
\begin{equation*}
\delta _{i}=\frac{2}{k_{\mathrm{B}}T}\frac{Z_{1i}}{Z_{0i}}=\frac{2\alpha }{%
e^{\alpha }-1}\left( 1-N_{i}\frac{e^{\alpha }-1}{e^{\alpha N_{i}}-1}\right)
\rightarrow \frac{2\alpha }{e^{\alpha }-1}\text{ as }N_{i}\rightarrow \infty 
\text{,}
\end{equation*}%
and, observing that $\alpha T=\Theta _{\mathrm{v}i}$ and $\dfrac{\mathrm{d}}{%
\mathrm{d}T}\alpha =-\dfrac{\alpha ^{2}}{\Theta _{\mathrm{v}i}}$, 
\begin{equation*}
S_{i}=\frac{\mathrm{d}}{\mathrm{d}T}\left( T\delta _{i}\right) =2\alpha
^{2}\left( \frac{e^{\alpha }}{\left( e^{\alpha }-1\right) ^{2}}-N_{i}^{2}%
\frac{e^{\alpha N_{i}}}{\left( e^{\alpha N_{i}}-1\right) ^{2}}\right)
\rightarrow \frac{2\alpha ^{2}e^{\alpha }}{\left( e^{\alpha }-1\right) ^{2}}%
\text{ as }N_{i}\rightarrow \infty \text{.}
\end{equation*}
\end{proof}

\section{Normalization factors for variable hard sphere collision
frequencies \label{AC}}

Recall the Beta function and its relation to the Gamma function%
\begin{equation*}
\boldsymbol{\beta }(s_{1},s_{2})=\int_{0}^{1}\nu ^{s_{1}-1}\left( 1-\nu
\right) ^{s_{2}-1}d\nu =\dfrac{\Gamma \left( s_{1}\right) \Gamma \left(
s_{2}\right) }{\Gamma \left( s_{1}+s_{2}\right) }\text{ for }\left\{
s_{1},s_{2}\right\} \subset (0,\infty )\text{.}
\end{equation*}%
We start with the proof of Prop. \ref{PVHSNF}.

\begin{proof}
(Prop. \ref{PVHSNF}) Noting that by definition $\left\Vert \mathbf{J}%
_{N}^{\prime }+\mathbf{J}_{N\ast }^{\prime }\right\Vert _{1}=J_{N}^{\prime
}+J_{N\ast }^{\prime }$ and $\left\Vert 2\boldsymbol{\alpha }_{N}+%
\boldsymbol{\beta }_{N}\right\Vert _{1}=2\alpha _{N}+\beta _{N}$, we derive%
\begin{eqnarray*}
&&\left( \frac{m}{4}\right) ^{\beta /2+1}\int\limits_{0}^{\infty
}\int\limits_{0}^{\infty }\int\limits_{0}^{\infty }\frac{\left(
J_{N}^{\prime }J_{N\ast }^{\prime }\right) ^{\alpha _{N}-1}\!\left(
J_{N}^{\prime }+J_{N\ast }^{\prime }\right) ^{\beta _{N}}}{\left\Vert 
\mathbf{J}_{N}^{\prime }+\mathbf{J}_{N\ast }^{\prime }\right\Vert
_{1}^{\left\Vert 2\boldsymbol{\alpha }_{N}+\boldsymbol{\beta }%
_{N}\right\Vert _{1}-1}}\left\Vert \mathbf{J}_{0}^{\prime }+\mathbf{J}%
_{0\ast }^{\prime }\right\Vert _{1}^{\left\Vert 2\boldsymbol{\alpha }+%
\boldsymbol{\beta }\right\Vert _{1}-1} \\
&&\times \left\vert \mathbf{g}^{\prime }\right\vert ^{\beta +1}\boldsymbol{%
\delta }_{1}(\sqrt{\frac{4}{m}RE}-\left\vert \mathbf{g}^{\prime }\right\vert
)\,\mathrm{d}\left\vert \mathbf{g}^{\prime }\right\vert \,\mathrm{d}%
J_{N}^{\prime }\,\mathrm{d}J_{N\ast }^{\prime } \\
&=&E^{\left( \beta +1\right) /2+\left\Vert 2\boldsymbol{\alpha }+\boldsymbol{%
\beta }\right\Vert _{1}}\int_{0}^{1}\left( r_{N}\left( 1-r_{N}\right)
\right) ^{\alpha _{N}-1}\mathrm{d}r_{N} \\
&&\times \int_{0}^{1}R^{\left( \beta +1\right) /2}\left( 1-R\right)
^{\left\Vert 2\boldsymbol{\alpha }+\boldsymbol{\beta }\right\Vert _{1}-1}%
\mathrm{d}R \\
&=&E^{\left( \beta +1\right) /2+\left\Vert 2\boldsymbol{\alpha }+\boldsymbol{%
\beta }\right\Vert _{1}}\frac{\Gamma ^{2}\left( \alpha _{N}\right) }{\Gamma
\left( 2\alpha _{N}\right) }\frac{\Gamma \left( \left( \beta +3\right)
/2\right) \Gamma \left( \left\Vert 2\boldsymbol{\alpha }+\boldsymbol{\beta }%
\right\Vert _{1}\right) }{\Gamma \left( \left\Vert 2\boldsymbol{\alpha }+%
\boldsymbol{\beta }\right\Vert _{1}+\left( \beta +3\right) /2\right) }\text{.%
}
\end{eqnarray*}%
Similarly, we obtain%
\begin{eqnarray*}
&&\!\!\!\int\limits_{0}^{\infty }\int\limits_{0}^{\infty }\frac{\left(
J_{i}^{\prime }J_{i\ast }^{\prime }\right) ^{\alpha _{i}-1}\left(
J_{i}^{\prime }+J_{i\ast }^{\prime }\right) ^{\beta _{i}}}{\left\Vert 
\mathbf{J}_{i}^{\prime }+\mathbf{J}_{i\ast }^{\prime }\right\Vert
_{1}^{\left\Vert 2\boldsymbol{\alpha }_{i}+\boldsymbol{\beta }%
_{i}\right\Vert _{1}-1}}\left\Vert \mathbf{J}_{i+1}^{\prime }+\mathbf{J}%
_{i+1\ast }^{\prime }\right\Vert _{1}^{\left\Vert 2\boldsymbol{\alpha }%
_{i+1}+\boldsymbol{\beta }_{i+1}\right\Vert _{1}-1}\mathrm{d}J_{i}^{\prime }%
\mathrm{d}J_{i\ast }^{\prime } \\
&=&\!\!\!\frac{\Gamma ^{2}\left( \alpha _{i}\right) }{\Gamma \left( 2\alpha
_{i}\right) }\int\limits_{0}^{\infty }\frac{\left( J_{i}^{\prime }+J_{i\ast
}^{\prime }\right) ^{2\alpha _{i}+\beta _{i}-1}}{\left\Vert \mathbf{J}%
_{i}^{\prime }+\mathbf{J}_{i\ast }^{\prime }\right\Vert _{1}^{2\alpha
_{i}+\beta _{i}}}\!\left( \frac{\left\Vert \mathbf{J}_{i+1}^{\prime }+%
\mathbf{J}_{i+1\ast }^{\prime }\right\Vert _{1}}{\left\Vert \mathbf{J}%
_{i}^{\prime }+\mathbf{J}_{i\ast }^{\prime }\right\Vert _{1}}\right)
^{\!\!\left\Vert 2\boldsymbol{\alpha }_{i+1}+\boldsymbol{\beta }%
_{i+1}\right\Vert _{1}-1}\!\!\!\!\!\!\mathrm{d}(J_{i}^{\prime }+J_{i\ast
}^{\prime }) \\
&=&\!\!\!\frac{\Gamma ^{2}\left( \alpha _{i}\right) }{\Gamma \left( 2\alpha
_{i}\right) }\int_{0}^{1}R_{i+1}^{2\alpha _{i}+\beta _{i}-1}\left(
1-R_{i+1}\right) ^{\left\Vert 2\boldsymbol{\alpha }_{i+1}+\boldsymbol{\beta }%
_{i+1}\right\Vert _{1}-1}\mathrm{d}R_{i+1} \\
&=&\!\!\!\frac{\Gamma ^{2}\left( \alpha _{i}\right) }{\Gamma \left( 2\alpha
_{i}\right) }\frac{\Gamma \left( 2\alpha _{i}+\beta _{i}\right) \Gamma
\left( \left\Vert 2\boldsymbol{\alpha }_{i+1}+\boldsymbol{\beta }%
_{i+1}\right\Vert _{1}\right) }{\Gamma \left( \left\Vert 2\boldsymbol{\alpha 
}_{i}+\boldsymbol{\beta }_{i}\right\Vert _{1}\right) }\text{ \ for }i\in
\left\{ 0,...,N-1\right\} \text{.}
\end{eqnarray*}%
Now we can conclude that%
\begin{eqnarray*}
\Upsilon _{\mathrm{VHS}} &=&\frac{\pi }{m}\int_{\mathbb{R}^{3}\times \mathbb{%
S}^{2}\times \mathbb{R}_{+}^{2N+3}}\left\vert \mathbf{g}^{\prime
}\right\vert ^{\beta +1}\prod_{i=0}^{N}\left( \left( J_{i}^{\prime }J_{i\ast
}^{\prime }\right) ^{\alpha _{i}-1}\left( J_{i}^{\prime }+J_{i\ast }^{\prime
}\right) ^{\beta _{i}}\right) \\
&&\times \boldsymbol{\delta }_{1}(\sqrt{\frac{4}{m}RE}-\left\vert \mathbf{g}%
^{\prime }\right\vert )\,\mathrm{d}\mathbf{G}^{\prime }\mathrm{d}\boldsymbol{%
\sigma \,}\,\mathrm{d}\!\left\vert \mathbf{g}^{\prime }\right\vert \,\mathrm{%
d}\mathbf{J}^{\prime }\mathrm{d}\mathbf{J}_{\ast }^{\prime } \\
&=&\frac{C}{C_{\mathrm{VHS}}}\frac{\pi 4^{\left( \beta +1\right) /2}}{%
m^{\left( \beta +3\right) /2}}E^{\zeta +\left( \beta +1\right) /2+\left\Vert
2\boldsymbol{\alpha }+\boldsymbol{\beta }\right\Vert _{1}}\text{,}
\end{eqnarray*}%
where%
\begin{equation*}
C_{\mathrm{VHS}}=C\frac{\Gamma \left( \left\Vert 2\boldsymbol{\alpha }+%
\boldsymbol{\beta }\right\Vert _{1}+\left( \beta +3\right) /2\right) }{%
\Gamma \left( \left( \beta +3\right) /2\right) }\prod_{i=0}^{N}\frac{\Gamma
\left( 2\alpha _{i}\right) }{\Gamma ^{2}\left( \alpha _{i}\right) \Gamma
\left( 2\alpha _{i}+\beta _{i}\right) }\text{.}
\end{equation*}
\end{proof}

Similarly, note---in the notation of Sec. \ref{SEERV}---that for an
arbitrary smooth function $h=h(J)$%
\begin{eqnarray*}
&&\int_{0}^{\infty }\int_{0}^{\infty }\left( \frac{J^{\prime }}{J^{\prime
}+J_{\ast }^{\prime }}\frac{J_{\ast }^{\prime }}{J^{\prime }+J_{\ast
}^{\prime }}\right) ^{e^{-\Theta _{\mathrm{v}}/T_{\mathrm{vb}%
}}-1}h(J^{\prime }+J_{\ast }^{\prime })\boldsymbol{\delta }_{1}(\Delta J)\,%
\mathrm{d}J^{\prime }\mathrm{d}J_{\ast }^{\prime } \\
&=&\int_{0}^{1}\left( r_{1}\left( 1-r_{1}\right) \right) ^{e^{-\Theta _{%
\mathrm{v}}/T_{\mathrm{vb}}}-1}\mathrm{d}r_{1}\int_{0}^{\infty }\left(
J^{\prime }+J_{\ast }^{\prime }\right) h(J^{\prime }+J_{\ast }^{\prime })%
\boldsymbol{\delta }_{1}(\Delta J)\,\mathrm{d}(J^{\prime }+J_{\ast }^{\prime
}) \\
&=&\frac{\Gamma ^{2}\left( e^{-\Theta _{\mathrm{v}}/T_{\mathrm{vb}}}\right) 
}{\Gamma \left( 2e^{-\Theta _{\mathrm{v}}/T_{\mathrm{vb}}}\right) }\left(
J+J_{\ast }\right) h(J+J_{\ast })\text{,}
\end{eqnarray*}%
we end up in the normalization function for the vibrationally resonant case%
\begin{eqnarray*}
\Upsilon _{\mathrm{vr}} &=&E^{\zeta }\frac{\pi }{m}\int_{\mathbb{R}%
_{+}^{5}}\left( I^{\prime }I_{\ast }^{\prime }\right) ^{\delta _{\mathrm{rt}%
}/2-1}\left( I^{\prime }+I_{\ast }^{\prime }\right) ^{\boldsymbol{\beta }_{%
\mathrm{rt}}}\left( J^{\prime }J_{\ast }^{\prime }\right) ^{e^{-\Theta _{%
\mathrm{v}}/T_{\mathrm{vb}}}-1}\left( J^{\prime }+J_{\ast }^{\prime }\right)
^{\beta _{\mathrm{vb}}} \\
&&\times \left\vert \mathbf{g}^{\prime }\right\vert ^{\beta _{\mathrm{tr}}+1}%
\boldsymbol{\delta }_{1}(\sqrt{\frac{4}{m}RE_{\mathrm{vr}}}-\left\vert 
\mathbf{g}^{\prime }\right\vert )\boldsymbol{\delta }_{1}\!\left( \Delta
J\right) \mathrm{d}\!\left\vert \mathbf{g}^{\prime }\right\vert \mathrm{d}%
I^{\prime }\mathrm{d}I_{\ast }^{\prime }\mathrm{d}J^{\prime }\mathrm{d}%
J_{\ast }^{\prime } \\
&=&\frac{C}{C_{\mathrm{vr}}}\frac{\pi 4^{\left( \beta _{\mathrm{tr}%
}+1\right) /2}}{m^{\left( \beta _{\mathrm{tr}}+3\right) /2+1}}E^{\zeta }E_{%
\mathrm{vr}}^{\delta _{\mathrm{rt}}+\boldsymbol{\beta }_{\mathrm{rt}}+\left(
\beta _{\mathrm{tr}}+1\right) /2}\left( J+J_{\ast }\right) ^{2e^{-\Theta _{%
\mathrm{v}}/T_{\mathrm{vb}}}+\beta _{\mathrm{vb}}-1}\text{,}
\end{eqnarray*}%
where%
\begin{equation*}
C_{\mathrm{vr}}=\frac{\Gamma \left( \delta _{\mathrm{rt}}+\beta _{\mathrm{rt}%
}+\left( 3+\beta _{\mathrm{tr}}\right) /2\right) \Gamma \left( \delta _{%
\mathrm{rt}}\right) \Gamma \left( 2e^{-\Theta _{\mathrm{v}}/T_{\mathrm{vb}%
}}\right) }{\Gamma \left( \left( 3+\beta _{\mathrm{tr}}\right) /2\right)
\Gamma \left( \delta _{\mathrm{rt}}+\beta _{\mathrm{rt}}\right) \Gamma
^{2}\left( \delta _{\mathrm{rt}}/2\right) \Gamma ^{2}\left( e^{-\Theta _{%
\mathrm{v}}/T_{\mathrm{vb}}}\right) }C\text{.}
\end{equation*}%
Furthermore, we can apply similar arguments to obtain the normalization
function for the fully resonant case%
\begin{eqnarray*}
\Upsilon _{\mathrm{r}} &=&E^{\zeta }\frac{\pi }{m}\int_{\mathbb{R}%
_{+}^{5}}\left( I^{\prime }I_{\ast }^{\prime }\right) ^{\delta _{\mathrm{rt}%
}/2-1}\left( J^{\prime }J_{\ast }^{\prime }\right) ^{e^{-\Theta _{\mathrm{v}%
}/T_{\mathrm{vb}}}-1}\left( I^{\prime }+I_{\ast }^{\prime }\right) ^{%
\boldsymbol{\beta }_{\mathrm{rt}}}\left( J^{\prime }+J_{\ast }^{\prime
}\right) ^{\beta _{\mathrm{vb}}} \\
&&\times \left\vert \mathbf{g}^{\prime }\right\vert ^{\beta _{\mathrm{tr}}+1}%
\boldsymbol{\delta }_{1}\!\left( \Delta I\right) \boldsymbol{\delta }%
_{1}(\Delta J)\boldsymbol{\delta }_{1}(\left\vert \mathbf{g}\right\vert
-\left\vert \mathbf{g}^{\prime }\right\vert )\,\,\mathrm{d}\!\left\vert 
\mathbf{g}^{\prime }\right\vert \,\mathrm{d}I^{\prime }\mathrm{d}I_{\ast
}^{\prime }\mathrm{d}J^{\prime }\mathrm{d}J_{\ast }^{\prime } \\
&=&\frac{C}{C_{\mathrm{r}}}\frac{\pi }{m}E^{\zeta }\left\vert \mathbf{g}%
\right\vert ^{\beta _{\mathrm{tr}}+1}\left( I+I_{\ast }\right) ^{\delta _{%
\mathrm{rt}}+\boldsymbol{\beta }_{\mathrm{rt}}-1}\left( J+J_{\ast }\right)
^{2e^{-\Theta _{\mathrm{v}}/T_{\mathrm{vb}}}+\beta _{\mathrm{vb}}-1}\text{,}
\end{eqnarray*}%
where%
\begin{equation*}
C_{\mathrm{r}}=\frac{\Gamma \left( \delta _{\mathrm{rt}}\right) \Gamma
\left( 2e^{-\Theta _{\mathrm{v}}/T_{\mathrm{vb}}}\right) }{\Gamma ^{2}\left(
\delta _{\mathrm{rt}}/2\right) \Gamma ^{2}\left( e^{-\Theta _{\mathrm{v}}/T_{%
\mathrm{vb}}}\right) }C\text{.}
\end{equation*}
\end{appendices}


\begin{thebibliography}{10}

\bibitem{AB-26}
K.~Aoki and N.~Bernhoff, {\em Two-temperature fluid models for a polyatomic gas
  based on kinetic theory for nearly resonant collisions}, J. Stat. Phys., 193
  (2026), pp.~44:1--47.

\bibitem{AMR-24}
T.~Arima, A.~Mentrelli, and T.~Ruggeri, {\em A novel {ES-BGK} model for
  non-polytropic gases with internal state density independent of temperature},
  J. Stat. Phys., 191 (2024), pp.~95:1--34.

\bibitem{BDM4-20}
C.~Baranger, Y.~Dauvois, G.~Marois, J.~Mathe, J.~Mathiaud, and L.~Mieussens,
  {\em A {BGK} model for high temperature rarefied gas flows}, Eur. J. Mech. B
  Fluids., 80 (2020), pp.~1--12.

\bibitem{Be-23b}
N.~Bernhoff, {\em Linearized {B}oltzmann collision operator: {II.} {P}olyatomic
  molecules modeled by a continuous internal energy variable}, Kinet. Relat.
  Models, 16 (2023), pp.~828--849.

\bibitem{Be-24a}
N.~Bernhoff,  {\em Compactness property
  of the linearized {B}oltzmann collision operator for a mixture of monatomic
  and polyatomic species}, J. Stat. Phys., 191 (2024), pp.~32:1--35.

\bibitem{Be-24c}
N.~Bernhoff,  {\em Linearized
  {B}oltzmann collision operator for a mixture of monatomic and polyatomic
  chemically reacting species}, J. Math. Chem., 62 (2024), pp.~1935--1964.

\bibitem{Be-26a}
N.~Bernhoff,  {\em Half-space problems
  for the {B}oltzmann equation for polyatomic gases}, Ric. Mat., 75 (2026), pp.~3001-3016.

\bibitem{BBCG-26}
N.~Bernhoff, L.~Boudin, M.~Colic, and B.~Grec, {\em Compactness of linearized
  {B}oltzmann operators for polyatomic gases}, in Mathematical Models for
  Interacting Dynamics on Networks, M.~Colic, J.~Giesselmann, J.~Gluck, M.~K.
  Fijavz, A.~Mauroy, and D.~Mugnolo, eds., Birkhauser, 2025, pp.~85--120.

\bibitem{BL-75}
C.~Borgnakke and P.~Larsen, {\em Statistical collision model for
  {M}onte-{C}arlo simulation of polyatomic mixtures}, J. Comput. Phys., 18
  (1975), pp.~405--420.

\bibitem{BBG-21}
T.~Borsoni, M.~Bisi, and M.~Groppi, {\em A general framework for the kinetic
  modelling of polyatomic gases}, Commun. Math. Phys., 393 (2021),
  pp.~215--266.

\bibitem{BBS-23}
T.~Borsoni, L.~Boudin, and F.~Salvarani, {\em Compactness property of the
  linearized {B}oltzmann operator for a polyatomic gas undergoing resonant
  collisions}, J. Math. Anal. Appl., 517 (2023), pp.~126579:1--30.

\bibitem{BRS-24}
L.~Boudin, A.~Rossi, and F.~Salvarani, {\em A kinetic model of polyatomic gas
  with resonant collisions}, Ric. Mat., 73 (2024), pp.~2411--2424.

\bibitem{BDLP-94}
J.-F. Bourgat, L.~Desvillettes, P.~{Le Tallec}, and B.~Perthame, {\em
  Microreversible collisions for polyatomic gases and {B}oltzmann's theorem},
  Eur. J. Mech. B Fluids, 13 (1994), pp.~237--254.

\bibitem{BP-25}
S.~Brull and A.~Pollino, {\em An {ES-BGK} model for non polytropic gases with a
  general framework}, Kinet. Relat. Models, 18 (2025), pp.~950--965.

\bibitem{WCU-64}
C.~S.~W. Chang, G.~E. Uhlenbeck, and J.~de~Boer, {\em Part {C}. {T}he heat
  conductivity and viscosity of polyatomic gases}, in Studies in Statistical
  Mechanics, J.~de~Boer and G.~E. Uhlenbeck, eds., vol.~II, North-Holland,
  Amsterdam, 1964, pp.~241--268.

\bibitem{DMM-21}
Y.~Dauvois, J.~Mathiaud, and L.~Mieussens, {\em An {ES-BGK} model for
  polyatomic gases in rotational and vibrational nonequilibrium}, Eur. J. Mech.
  B Fluids., 88 (2021), pp.~1--16.

\bibitem{ErnGio-94}
A.~Ern and V.~Giovangigli, {\em Multicomponent Transport Algorithms},
  Springer-Verlag, 1994.

\bibitem{GP-23}
I.~Gamba and M.~Pavic-Colic, {\em On the {C}auchy problem for {B}oltzmann
  equation modelling a polyatomic gas}, J. Math. Phys., 64 (2023),
  pp.~013303:1--51.

\bibitem{GS-99}
M.~Groppi and G.~Spiga, {\em Kinetic approach to chemical reactions and
  inelastic transitions in a rarefied gas}, J. Math. Chem., 26 (1999),
  pp.~197--219.

\bibitem{KKA-19}
S.~Kosuge, H.-W. Kuo, and K.~Aoki, {\em A kinetic model for a polyatomic gas
  with temperature-dependent specific heats and its application to shock-wave
  structure}, J. Stat. Phys., 177 (2019), pp.~209--251.

\bibitem{MMP-22}
J.~Mathiaud, L.~Mieussens, and M.~Pfeiffer, {\em An {ES-BGK} model for diatomic
  gases with correct relaxation rates for internal energies}, Eur. J. Mech. B
  Fluids., 96 (2022), pp.~65--77.

\bibitem{PS-22}
M.~Pavic-Colic and S.~Simic, {\em Kinetic description of polyatomic gases with
  temperature-dependent specific heats}, Phys. Rev. Fluids, 7 (2022),
  pp.~083401:1--20.

\bibitem{RS-16}
B.~Rahimi and H.~Struchtrup, {\em Macroscopic and kinetic modelling of rarefied
  polyatomic gases}, J. Fluid. Mech., 806 (2016), pp.~437--505.

\end{thebibliography}
\end{document}